\documentclass[11pt,reqno]{amsart}
\usepackage[a4paper,margin=1.1in]{geometry}

\usepackage{amsmath,amssymb,amsthm,mathtools,mathrsfs}
\usepackage[T1]{fontenc}
\usepackage{lmodern,microtype}
\usepackage{booktabs,tabularx,array,enumitem}
\usepackage{xcolor}
\usepackage{hyperref}
\hypersetup{colorlinks,linkcolor={red!50!black},citecolor={blue!50!black},urlcolor={blue!75!black}}

\hypersetup{pdftitle={Positive Cluster Formulas for the Brylinski\textendash{}Kostant Filtration},pdfauthor={JiaRui Fei and Minruo Zhang},bookmarksdepth=2}

\numberwithin{equation}{section}
\allowdisplaybreaks

\newtheorem{theorem}{Theorem}[section]
\newtheorem{prop}[theorem]{Proposition}
\newtheorem{lemma}[theorem]{Lemma}
\newtheorem{cor}[theorem]{Corollary}
\theoremstyle{definition}

\theoremstyle{remark}
\newtheorem{remark}[theorem]{Remark}
\theoremstyle{plain}
\newtheorem{mainthm}{Theorem}

\newcommand{\NN}{\mathbb N}
\newcommand{\ZZ}{\mathbb Z}
\newcommand{\QQ}{\mathbb Q}
\newcommand{\CC}{\mathbb C}
\newcommand{\iw}{\mathbf i}
\newcommand{\pP}[1]{[#1]_+}
\newcommand{\ord}{\operatorname{ord}}
\newcommand{\lc}{\operatorname{lc}}
\newcommand{\lead}{\operatorname{lead}}
\newcommand{\ind}{\mathbf 1}
\newcommand{\subhead}[1]{\par\smallskip\noindent\textbf{#1.}\enspace}
\setlist{leftmargin=*,itemsep=2pt,topsep=4pt}
\makeatletter
\AtBeginDocument{\begingroup\small\check@mathfonts\endgroup}
\makeatother

\makeatletter
\renewcommand{\@defaultbiblabelstyle}[1]{[#1]}
\makeatother

\begin{document}
\raggedbottom
\title[Positive Cluster Formulas for the Brylinski--Kostant Filtration]{Positive Cluster Formulas for\\ the Brylinski--Kostant Filtration}
\author{JiaRui Fei}
\address[JiaRui Fei]{School of Mathematical Sciences, Shanghai Jiao Tong University, China}
\email[JiaRui Fei]{jiarui@sjtu.edu.cn}
\author{Minruo Zhang}
\address[Minruo Zhang]{School of Mathematical Sciences, Shanghai Jiao Tong University, China}
\email[Minruo Zhang]{minruozhang@sjtu.edu.cn}
\thanks{Both authors were supported in part by the National Natural Science Foundation of China (No. 12571038).}

\subjclass[2020]{Primary 13F60; Secondary 05E10, 17B10}
\date{}
\dedicatory{}
\keywords{Cluster algebras, Brylinski--Kostant filtration, graded weight multiplicities, string parameters, $F$-polynomials}

\begin{abstract}
We refine the graded weight multiplicities of the Brylinski--Kostant filtration by crystal strings. The {first degree} of a string is the least filtration degree of a weight vector with that leading exponent. When the weight is dominant, summing the corresponding powers of $q$ gives Lusztig's $q$-analogue of weight multiplicity.
For any reduced word for the longest element of a finite Weyl group, we compute each first degree by a positive expression in initial monomials and the $F$-polynomial of one cluster monomial on the flag seed.
On an extended seed, we construct a single $F$-polynomial that records all strings and their first degrees for weight differences of height at most $H$. For fixed type and word, the size of this construction is polynomial in $H+1$. To recover the graded multiplicity alone, we need only $O(\log(H+2))$ mutations. When the weight fiber of the string polytope is a segment, the first degrees form a decreasing arithmetic progression in lexicographic order, and we recover them all within the same bound.
\end{abstract}
\maketitle
\setcounter{tocdepth}{1}
\tableofcontents

\renewcommand{\theequation}{\arabic{equation}}

\section*{Introduction}

A crystal string records how far a basis vector can be raised by successive simple root operators. The Brylinski--Kostant filtration measures how far a vector can be raised by their sum. How much of this filtration can we recover from the strings?

Every regular theta vector in a fixed weight space of the base affine space has the same filtration degree, the largest possible one. Yet all but one of its strings occur earlier as leading strings of linear combinations (Proposition~\ref{prop:top}). We ask for the first degree of each string. The answer depends on the order in which we apply the raising operators. We give positive formulas that recover these degrees from the cluster seed of a reduced word.

\subsection*{The first degree of a string}

Let $G$ be a simply connected complex semisimple group of rank $r>0$. Fix a pinning, write $\alpha_i,\omega_i$ for the simple roots and fundamental weights, and let $E$ be the sum of the simple positive root vectors. For a dominant integral weight $\lambda$ let $V(\lambda)$ be the irreducible module of highest weight $\lambda$. On the weight space of weight $\mu$ the \emph{Brylinski--Kostant filtration} and its \emph{jump polynomial} are
\begin{equation}\label{eq:bk}
 F_d(\lambda,\mu)=V(\lambda)_\mu\cap\ker E^{d+1},
 \qquad
 K_{\lambda,\mu}(q)=\sum_{d\ge0}q^d\dim\bigl(F_d(\lambda,\mu)/F_{d-1}(\lambda,\mu)\bigr),
\end{equation}
where $F_d=0$ for $d<0$ and $q$ is an indeterminate. For dominant $\mu$ this is Lusztig's $q$-analogue of the weight multiplicity \cite{Br,JLZ,Lus}. We use \eqref{eq:bk} for every integral $\mu$, including the case $V(\lambda)_\mu=0$. We consider differences $\lambda-\mu=\sum_i\gamma_i\alpha_i$ with $\gamma_i\in\NN=\{0,1,\ldots\}$. We call $\gamma=(\gamma_i)_i$ the \emph{content} and $h=\sum_i\gamma_i$ its \emph{height}.

Choose a reduced word $\iw=(i_1,\ldots,i_N)$ for the longest Weyl group element $w_0$. Write $x_i(s)$ for the simple positive root subgroup and $[\mathrm{top}]$ for the coefficient along a fixed highest weight vector. For $0\ne v\in V(\lambda)_\mu$ the \emph{leading exponent} of $v$ is the lexicographically greatest exponent in
\[ [\mathrm{top}]\,x_{i_N}(s_N)\cdots x_{i_1}(s_1)v, \]
with $s_1$ taking first priority. Lemma~\ref{lem:strings} identifies the possible leading exponents with the \emph{raising strings} of the crystal. These record the successive maximal powers of the crystal raising operators in the order $i_1,\ldots,i_N$.

Call $a\in\NN^N$ a \emph{candidate} of content $\gamma$ if $\sum_{j:i_j=i}a_j=\gamma_i$ for every $i$. Its \emph{first degree} is
\begin{equation}\label{eq:first}
 c_\lambda(a)=\min\{d:\text{some nonzero }v\in F_d(\lambda,\mu)
                      \text{ has leading exponent }a\},
\end{equation}
with value $+\infty$ if $a$ does not occur. Row reduction in each $F_d$ counts the distinct leading exponents there. Taking successive differences gives
\[ K_{\lambda,\mu}(q)=\sum_{a:\,c_\lambda(a)<\infty}q^{c_\lambda(a)}, \]
where the sum runs over candidates of content $\gamma$. A permutation of the degrees preserves this polynomial, so assigning the correct degree to each string requires more information.

For instance, take the zero weight space in the adjoint representation of $\mathrm{SL}_3$ and the word $121$. Write $X,Y,Z$ for the entries in positions $(1,2),(2,3),(1,3)$ of an upper unitriangular matrix. In the function model of Section~\ref{sec:small}, the two basis vectors $XY-Z$ and $Z$ have strings $(1,1,0)$ and $(0,1,1)$. Right translation by $\exp(zE)$ adds $zY+z^2/2$ and $zX+z^2/2$, respectively. Their difference $XY-2Z$ has degree one and keeps the greater string $(1,1,0)$. The smaller string first occurs in degree two.

\subsection*{What the flag seed records}

The reduced word determines a flag seed for the base affine space. A fixed sequence of mutations gives a piecewise linear bijection of lattices
\[ g\longleftrightarrow(a,\lambda),\qquad g\in\ZZ^{N+r}, \]
where $g$ includes the frozen coordinates and $\lambda$ is in fundamental weight coordinates. For a regular theta function the two components on the right are its leading exponent and highest weight degree \cite{FeiTheta}. The inverse makes sense for absent candidates as well.

Let $Y_j$ be the initial coefficients for the square matrix $M=-B$ of Section~\ref{sec:flags}. We use ordinary coefficient mutation and \emph{principal polynomials}, the $F$-polynomials obtained by setting the initial cluster variables to one in the pattern with principal coefficients \cite{FZ}. Two such polynomials are \emph{compatible} if their variables belong to a common cluster. We call an expression \emph{positive} if we form it from Laurent monomials by multiplication, division and addition. On substituting $Y_j=t^{g_j}$ we write $\ord_t$ for the least exponent of $t$ and $\lc_t$ for its coefficient. Positivity makes the order of a sum the minimum of the orders of its summands. When several summands attain the minimum, their lowest coefficients add. We use the first rule to find a degree and the second to count its multiplicity.

For both strings in the adjoint example, a single mutation suffices (Section~\ref{sec:small}). Its principal polynomial $1+Y_1$ gives
\[ c_\lambda(a)=1+\ord_t\bigl(Y_3(1+Y_1)\bigr)=1+a_3. \]
Thus a positive expression in the flag coefficients detects the cancellation between $XY-Z$ and $Z$.

In every type the exchange factors cancel in the products that record the highest weight and content (Proposition~\ref{prop:tel}). Both are therefore orders of initial monomials. To compare a string with \emph{all} candidates up to height $H$ we need just one more function on the flag seed, the principal polynomial $\Phi$ of a cluster monomial. Only the powers of its factors depend on $H$.

An \emph{extension} keeps $M$ as a principal submatrix of a skew-symmetrizable exchange matrix. The new coefficients are Laurent monomials in the $Y_j$, the parameter $t$ and, when needed, independent variables of order zero called \emph{markers}. Passing to an extension allows us to realize the positive operations themselves by mutations. For fixed type, word and height bound, we choose all substitutions and mutations before specifying $g$. We count mutations and added vertices before expanding the polynomials.

\begin{mainthm}\label{thm:one}
Fix a nonnegative integer $H$. For every dominant integral $\lambda$ and every candidate $a$ of height $h\le H$, the first degree, truncated at $H+1$, is the order of a positive expression in initial monomials and $\Phi$ on the original flag seed. On an extension there are two compatible principal polynomials $P_0,P_1$ such that
\[ \ord_t(P_0/P_1)=\widehat c_\lambda(a):=\min\{c_\lambda(a),H+1\}. \]
A single ordinary coefficient also realizes this order. At fixed type and word the construction takes time polynomial in $H+1$.
\end{mainthm}

Every occurring string has first degree at most $h$. Thus the value $H+1$ detects absence, even when the highest weight is arbitrarily large. To prove Theorem~\ref{thm:one} we compare two subspaces of $F_d$. In one we allow leading exponents at most $a$, in the other only exponents strictly below $a$. Their dimensions differ by one exactly when $d\ge c_\lambda(a)$. Section~\ref{sec:rank} turns this difference into the order of the quotient above.

The first degree also has a representation-theoretic interpretation. Order the strings increasingly and let $W_j$ be the span of the first $j$ theta vectors. If $a$ is the $j$th string, then $E^kW_j/E^kW_{j-1}$ is a line precisely for $0\le k\le c_\lambda(a)$. These lines give a representation of the Kronecker quiver. The associated cluster variable has $g$-coordinate $-c_\lambda(a)$ at the sink (Proposition~\ref{prop:krvar}).

\subsection*{The cost of remembering the strings}

On extensions of the flag seed we can recover the jump polynomial more economically. We keep the hypotheses of Theorem~\ref{thm:one}.

\begin{mainthm}\label{thm:two}
A single principal polynomial $P$ has lowest coefficient
\[ \lc_t P=1+wK_{\lambda,\mu}(q). \]
Using only the initial monomials for $\lambda$ and $\gamma$ together with $t,w,q$, we need $O(\log(H+2))$ mutations and added vertices. For one lowest coefficient after fixed monomial substitutions this mutation bound is optimal up to a constant factor.
\end{mainthm}

To remember the strings, introduce markers $X=(X_1,\ldots,X_N)$ and $z$. Write $X^b=\prod_j X_j^{b_j}$ and $\ind_{\{b=a\}}$ for the indicator of equality. The factor containing $z$ singles out the candidate $a$.

\begin{mainthm}\label{thm:marked}
A single principal polynomial $P^\sharp$ satisfies
\[ \lc_t P^\sharp=1+w\sum_{\substack{b\text{ of content }\gamma\\ c_\lambda(b)<\infty}}X^bq^{c_\lambda(b)}(1+z\ind_{\{b=a\}}). \]
At fixed type and word the construction has polynomial size in $H+1$.
\end{mainthm}

For the adjoint example, setting $z=0$ gives $1+w(qX_1X_2+q^2X_2X_3)$. The coefficient of $wq$ identifies $(1,1,0)$ as the string that first occurs in degree one. Setting all $X_i=1$ gives $1+w(q+q^2)$, which is unchanged if we interchange the degrees.

Sections~\ref{sec:strings}--\ref{sec:rank} prove Theorems~\ref{thm:one} and~\ref{thm:marked}. Even when several strings first occur in the same degree, we can distinguish them in the polynomial model of the filtration. As we admit successive strings in lexicographic order, each adds one leading monomial. Theorem~\ref{thm:grecord} recovers this monomial from the flag seed.

A \emph{charge assignment} attaches a nonnegative integer $d_\lambda(b)$ to each occurring string so that $\sum_b q^{d_\lambda(b)}=K_{\lambda,\mu}(q)$ at each weight. We can prescribe the actual first degrees both near the top of the filtration and at the beginning of the lexicographic order.

\begin{mainthm}\label{thm:assignment}
Fix the root system and reduced word. For every integer $K\ge1$ there is a computable charge assignment $d^{(K)}$, independent of $H$, agreeing with $c_\lambda$ on the first $K$ strings of each weight space in increasing lexicographic order, or on all strings if there are fewer. Moreover, for every occurring string $b$ of height $h$,
\begin{equation}\label{eq:agreement}
 \min\{K,h-d^{(K)}_\lambda(b)\}=\min\{K,h-c_\lambda(b)\}.
\end{equation}
For $h\le H$ the following formulas hold on extensions of the flag seed.
\begin{enumerate}[label=\textup{(\roman*)}]
\item An ordinary coefficient and a quotient of two compatible principal polynomials each have order $d^{(K)}_\lambda(a)$ for each occurring $a$.
\item One principal polynomial has lowest coefficient
\[ 1+w\sum_{b\ \mathrm{occurring\ at}\ (\lambda,\mu)} X^b q^{d^{(K)}_\lambda(b)}(1+z\ind_{\{b=a\}}). \]
\end{enumerate}
Each construction uses at most $C\log(H+2)+P(K)$ mutations and added vertices, where $C$ and the polynomial $P$ depend only on the type and word. After a fixed computation the preparation time is polynomial in $K$ and $\log(H+2)$.
\end{mainthm}

For sufficiently small $\epsilon>0$ take $K=\lfloor(\log_2(H+2))^\epsilon\rfloor$. We then recover all first degrees in logarithmic length on weight spaces of dimension at most $K$.

When the weight fiber of the string polytope is a segment, we recover all first degrees in logarithmic length without any multiplicity bound. In fact, the jump polynomial and the order of the strings then determine every first degree. If the lattice points are $a_0<\cdots<a_{m-1}$ in lexicographic order and $m\ge2$, Theorem~\ref{thm:segment} gives $c_\lambda(a_j)=h-ej$. The step $e$ is a positive integer bounded in terms of the root system and the word alone.

The pairs $(\lambda,b)$ with $h-c_\lambda(b)\ge K$ form an ideal in the string monoid. Using the specialization theorem of Ginzburg and Riche \cite{GR}, we bound the sizes of its generators and recover $\min\{K,h-c_\lambda(b)\}$ on the original seed at every height. For the first $K$ strings, removing a common Cartan factor reduces the height to $O(K)$.

For Theorems~\ref{thm:two} and~\ref{thm:assignment} we count standard monomials in binary. We match them with strings by a theorem of Cluckers and Halupczok \cite{CH} and change polynomially many matches per weight to enforce \eqref{eq:agreement}. Only the last $O(\log(K+1))$ digits require a number of states that grows with $K$.

\subsection*{When does one formula work at every height?}

Theorem~\ref{thm:vectors} gives one positive expression at every height for the modules $V(m\omega_1+m'\omega_{n-1})$ in type $A_{n-1}$ and $V(m\omega_1)$ in types $C_n,D_n$, for every reduced word. For $V(m\omega_1)$ in $B_n$ this holds precisely when the short color comes last in the order of first occurrences. For the other words the only extra term depends on parity.

The two words in type $C_2$ already give different answers on $V(m\omega_2)_0$. For $2121$ the first degree is $2m-2a_1$. For $1212$ the string $(m,m,0,0)$ first occurs in degree $2\lceil m/2\rceil$. On this ray, for $0\le m\le M$, the exact minimum is $\lceil\log_2(M+1)\rceil$ mutations for a quotient of principal polynomials of two compatible cluster monomials without an extra monomial factor (Theorem~\ref{thm:sharp}).

\renewcommand{\theequation}{\thesection.\arabic{equation}}

\section{Strings and the two degree tests}\label{sec:strings}

A weight vector determines a polynomial on the positive unipotent subgroup. Two features of this polynomial will matter. In the coordinates of a reduced word, the greatest monomial gives the string. In the coordinates of Section~\ref{sec:moment}, the total degree gives the filtration step. We first explain how to recognize the polynomials that can occur.

Let $T$ be the maximal torus of the pinning and let $U,U^-$ be the corresponding positive and negative maximal unipotent subgroups. Write $A_{ij}=\langle\alpha_i^\vee,\alpha_j\rangle$ for the Cartan entries and $\lambda_i=\langle\alpha_i^\vee,\lambda\rangle$ for the fundamental coordinates of $\lambda$. Denote the pinned raising and lowering operators by $e_i,f_i$. Thus $x_i(s)=\exp(se_i)$ and $E=\sum_i e_i$. For $v\in V(\lambda)$ and $u\in U$ let
\[ f_v(u)=[\mathrm{top}]\,uv,\qquad x_{\iw}(s)=x_{i_N}(s_N)\cdots x_{i_1}(s_1). \]
The map $v\mapsto f_v$ is injective, since the highest coefficient and its translates by $U$ span the dual module. By \cite[Proposition~1.1]{BZchart} applied to the reversed word, $x_\iw$ has dense image in $U$. For $v\ne0$ we can therefore write $\lead(v)$ for the lexicographically greatest exponent of $f_v(x_\iw(s))$, comparing $s_1$ first. If $v$ has weight $\mu$, conjugation by $T$ shows that every monomial has content $\gamma$.

To find the raising string of a crystal element, apply $\widetilde e_{i_1}$ as many times as possible, then $\widetilde e_{i_2}$, and so on through the word $\iw$. The string records the successive powers.

\begin{lemma}\label{lem:strings}
As $v$ runs through the nonzero vectors of $V(\lambda)_\mu$, the exponents $\lead(v)$ run through the raising strings of weight $\mu$ in the crystal of $V(\lambda)$. On any subspace $W\subseteq V(\lambda)_\mu$ there are exactly $\dim W$ distinct leading exponents.
\end{lemma}
\begin{proof}
In a \emph{perfect basis}, a weight basis compatible with the simple raising operators, the greatest nonvanishing power of $e_i$ on a basis vector agrees with the corresponding crystal power. It takes the vector to a nonzero multiple of the basis vector at the top of its $i$-string \cite[\S2]{BKK}. Thus in the expansion of the first exponential $x_{i_1}(s_1)$ acting on that vector, the highest power of $s_1$ selects precisely this top. Continuing through $\iw$ gives the raising string. Since $\iw$ is a longest word, the final vector lies on the highest line. The inverse lowering operations recover the original label, so distinct basis vectors have distinct leading exponents. The greatest among those present in any linear combination survives. This recovers the description of string parameters by highest terms in \cite[Theorem~4.1]{Kaveh}, with our order of the factors.

For an arbitrary subspace $W$, order the monomials from greatest to least and write the coefficient vectors of a basis as rows. Row reduction leaves $\dim W$ pivots. These are exactly the possible leading positions on $W$.
\end{proof}

Each summand of $E$ reduces the height of the weight difference by one, so $F_h(\lambda,\mu)$ is the full weight space. For $h\le H$ the value $H+1$ in Theorem~\ref{thm:one} therefore detects precisely the absent strings.

\subsection{Degree tests by translation}

Let $\mathcal P_\gamma$ consist of the polynomials in $\CC[U]$ of content $\gamma$. Thus $f(tut^{-1})=\chi_\gamma(t)f(u)$ for $t\in T$, where $\chi_\gamma$ is the character $\sum_i\gamma_i\alpha_i$. Choose ordered root subgroup coordinates on $U$. The coordinate for $\beta$ has content given by the simple root coefficients of $\beta$, so only finitely many monomials have content $\gamma$. For computations we use the split rational form of these coordinates.

The next lemma separates two questions about $f\in\mathcal P_\gamma$. Left translations determine whether $f$ represents a vector of $V(\lambda)$. One right translation then determines when that vector enters the filtration.

\begin{lemma}\label{lem:tests}
The image of $F_d(\lambda,\mu)$ in $\mathcal P_\gamma$ consists exactly of the polynomials satisfying
\begin{equation}\label{eq:tests}
 \deg_z f(x_i(z)u)\le\lambda_i\quad(1\le i\le r),\qquad
 \deg_z f(u\exp(zE))\le d.
\end{equation}
One may replace $\lambda_i$ throughout these conditions by $\lambda'_i=\min(\lambda_i,\gamma_i)$.
\end{lemma}
\begin{proof}
Let $\mathfrak n^-=\operatorname{Lie}U^-$. Pair $f$ with a word $f_{j_1}\cdots f_{j_m}$ in the enveloping algebra of $\mathfrak n^-$ by taking the coefficient of $z_1\cdots z_m$ in
$f(x_{j_m}(z_m)\cdots x_{j_1}(z_1))$. The anti-involution exchanging $e_i$ and $f_i$ accounts for the reversed order. The Poincar\'e--Birkhoff--Witt theorem gives a perfect pairing in each content, as one also sees by differentiating in ordered root coordinates. If $v_\lambda$ denotes the chosen highest vector and the contravariant form satisfies $(v_\lambda,v_\lambda)=1$, the pairing of $f_v$ with a word $D$ is $(D v_\lambda,v)$.

The annihilator of the highest vector in this algebra is the left ideal generated by the $f_i^{\lambda_i+1}$ \cite[Theorem~27.14]{LieNotes}. Thus the polynomials $f_v$ are exactly the functionals vanishing on this ideal. Pairing $f$ with all products $D f_i^k$ for $k>\lambda_i$ tests all coefficients of $[z^k]f(x_i(z)u)$ in the variable $u$. The factor $f_i^k$ is on the right of the word, so $x_i(z)$ is on the left of $u$. This gives the first inequalities of \eqref{eq:tests}.

On the other hand, the coefficient of $z^k$ in $f_v(u\exp(zE))$ is $f_{E^k v}(u)/k!$. Injectivity gives the filtration test. Finally, content $\gamma$ already bounds $\deg_z f(x_i(z)u)$ by $\gamma_i$, since each power of $z$ uses one copy of $\alpha_i$. This proves the assertion about $\lambda'_i$.
\end{proof}

Write $\lambda'=\sum_i\lambda'_i\omega_i$ and $\mu'=\lambda'-\sum_i\gamma_i\alpha_i$. Replacing $(\lambda,\mu)$ by $(\lambda',\mu')$ preserves the filtered polynomial space and all its leading exponents. The inequality $\sum_i\lambda'_i\le h$ will let us bound the size of the construction independently of $\lambda$.

\subsection{Coordinates in which total degree gives the filtration}\label{sec:moment}

The right translation in Lemma~\ref{lem:tests} can be made linear in its parameter. In the resulting coordinates, we can read the filtration degree of any weight vector by counting factors in its monomials. A coordinate for a nonsimple root counts as one factor, whatever its root height. Section~\ref{sec:series} will relate these coordinates to the filtered evaluation map of Ginzburg and Riche \cite[\S\S2.6, 8.6]{GR}.

Let $\mathfrak n=\operatorname{Lie}U$. In the split rational form choose a nonzero root vector $e_\beta$ for each positive root $\beta$, using the pinning at simple roots. Write $X=\sum_{\beta>0}X_\beta e_\beta$. Let $\rho^\vee$ be the half-sum of the positive coroots and set $h_0=-\rho^\vee$. Our coordinates are given by
\[ \kappa(u)=\operatorname{Ad}_u h_0-h_0,\qquad p_v(X)=f_v\bigl(\kappa^{-1}(X)\bigr). \]
Indeed, write $\operatorname{ht}(\beta)$ for the sum of the simple root coefficients of $\beta$. Since $[e_\beta,h_0]=\operatorname{ht}(\beta)e_\beta$, the $\beta$ coordinate of $\kappa(u)$ is $\operatorname{ht}(\beta)$ times the corresponding root subgroup parameter plus a polynomial in parameters of lower height. We can therefore invert $\kappa$ successively in order of height. This gives a polynomial isomorphism $U\to\mathfrak n$, equivariant for conjugation by $T$.

We use \emph{Cartan multiplication}, the projection of $V(\lambda)\otimes V(\nu)$ onto its highest weight summand $V(\lambda+\nu)$ normalized to send the tensor product of the chosen highest vectors to the chosen highest vector.

\begin{prop}\label{prop:moment}
The filtration degree of every nonzero weight vector $v$ is $\deg p_v$, with each $X_\beta$ of degree one. Taking the degree $d$ homogeneous part of $p_v$ embeds $F_d(\lambda,\mu)/F_{d-1}(\lambda,\mu)$ in the space of polynomials of ordinary degree $d$ and content $\gamma$. With the highest weights and contents as gradings, these embeddings respect Cartan multiplication.
\end{prop}
\begin{proof}
Let $D=\deg p_v$ and let $p_{v,D}$ be its degree $D$ part. Since $[E,h_0]=E$,
\[ f_v(u\exp(sE))=p_v\bigl(\kappa(u)+s\operatorname{Ad}_u E\bigr). \]
Thus the filtration degree is at most $D$. To prove equality, we must show that the coefficient of $s^D$, namely $p_{v,D}(\operatorname{Ad}_u E)$, is nonzero for some $u$. This is where we use the weight of $v$.

Let $B=TU$. The orbit $\operatorname{Ad}_B E$ is dense in $\mathfrak n$. Indeed, $E$ belongs to a principal $\mathfrak{sl}_2$ triple with semisimple element $2\rho^\vee$. To obtain the lowering element, expand $2\rho^\vee$ in simple coroots and take the same combination of simple lowering operators. In every irreducible summand of the adjoint representation of the triple, raising maps each nonnegative weight space onto the space two weights higher. The nonnegative and positive parts are $\operatorname{Lie}B$ and $\mathfrak n$, respectively. Thus the orbit map has surjective differential at the identity.

The polynomial $p_{v,D}$ transforms by a single $T$-character. If it vanished on $\operatorname{Ad}_U E$, it would vanish on $\operatorname{Ad}_B E$ and hence on all of $\mathfrak n$. This contradicts the definition of $D$, proving the degree formula.

Taking the degree $d$ part on $F_d$ now has kernel $F_{d-1}$. If $vv'$ denotes the Cartan product, its normalization gives $f_{vv'}=f_vf_{v'}$, hence $p_{vv'}=p_vp_{v'}$. Their highest homogeneous parts multiply as well.
\end{proof}

\begin{cor}\label{cor:adjoint}
Suppose $G$ is simple with highest root $\theta$. Let $a$ be the greatest zero-weight string in the adjoint module for the chosen word. For $k\ge1$ the first nonzero step of the filtration on $V(k\theta)_0$ is the line $F_k(k\theta,0)$, and its leading string is $ka$. In particular $c_{k\theta}(ka)=k$.
\end{cor}
\begin{proof}
On the Cartan subalgebra $\operatorname{ad}e_{i_1}$ has image $\CC e_{i_1}$ and its square vanishes. It sends $h_0$ to $e_{i_1}$. Hence the first string entry of $h_0$ is maximal, and the one-dimensional image determines the remaining entries uniquely. This gives $\lead(h_0)=a$.

Take $e_\theta$ as the highest vector. Since $\operatorname{Ad}_{\kappa^{-1}(X)}h_0=h_0+X$, we have $p_{h_0}(X)=X_\theta$. Its $k$th Cartan power has polynomial $X_\theta^k$ and leading exponent $ka$. No other monomial of degree at most $k$ has content $k\theta$, since $\theta$ alone has maximal height. Proposition~\ref{prop:moment} gives the result.
\end{proof}

\subhead{The simple root operators}
We record how to find both the strings and the polynomials $p_v$ without choosing a basis in advance. Left multiplication by $x_i(s)$ sends $X$ to $s e_i+\exp(s\operatorname{ad}e_i)X$. Thus the first test in Lemma~\ref{lem:tests} says that the $(\lambda_i+1)$st power of the vector field $X\mapsto e_i+[e_i,X]$ kills the polynomial.

Right multiplication by $x_i(s)$ sends $X$ to $X+sY_i(X)$, where $Y_i(X)=\operatorname{Ad}_{\kappa^{-1}(X)}e_i$. Here $Y_i$ denotes a vector field only in this subsection. Its height-one part is $e_i$. Write $[Z]_\beta$ for the coefficient of $e_\beta$ in $Z$. For the remaining components we have
\[ [Y_i(X)]_\beta=\frac{[\, [X,Y_i(X)]\,]_\beta}{\operatorname{ht}(\beta)-1} \qquad(\operatorname{ht}(\beta)>1). \]
Indeed, the identity $[h_0+X,Y_i(X)]=-Y_i(X)$ determines each component from those of smaller height. Differentiating in the direction $Y_i(X)$ gives the action of $e_i$ on $p_v$.

For the lowering operators, write $h_i=[e_i,f_i]$, $X_i=X_{\alpha_i}$ and $\partial_Y$ for differentiation at $X$ in the direction $Y(X)$. Define $Z_i(X)\in\mathfrak n$ by
\[ \operatorname{Ad}_{\kappa^{-1}(X)} f_i=f_i+X_i h_i+Z_i(X). \]
Only the bracket of $e_i$ with $f_i$ contributes to the Cartan component. If $\pi_{\mathfrak n}$ denotes projection onto the sum of positive root spaces along the Cartan and negative root spaces, set $U_i(X)=\pi_{\mathfrak n}[X,f_i+X_i h_i]$.

\begin{lemma}\label{lem:lower}
For every positive root $\beta$ and simple index $i$, we have
\[ [Z_i]_\beta=\frac{[U_i+[X,Z_i]]_\beta}{1+\operatorname{ht}(\beta)},\qquad p_{f_i v}=\lambda_i X_i p_v+\partial_{U_i-Z_i}p_v. \]
\end{lemma}
\begin{proof}
Conjugate $[h_0,f_i]=f_i$ by $\kappa^{-1}(X)$ and take positive root components. This gives the recursion and $[Z_i,h_0+X]=U_i-Z_i$. To find the highest coefficient of $u f_i v$ for $u=\kappa^{-1}(X)$, use $u f_i v=(\operatorname{Ad}_u f_i)uv$. The term $f_i$ cannot contribute, and the term $X_i h_i$ contributes $\lambda_i X_i p_v$. The remaining term $Z_i$ differentiates by left translation in direction $Z_i(X)$ at $u$. In the $\kappa$ coordinates the direction is $[Z_i,h_0+X]$, proving the formula.
\end{proof}

Starting from the constant polynomial $1$, apply the lowering operators in all orders with $\gamma_i$ occurrences of color $i$. At each intermediate weight we need only a basis of the span obtained so far. This generates the required weight space, since $V(\lambda)$ is generated from its highest vector by the simple lowering operators.

Conversely, to compute $\lead(v)$ apply the raising fields $Y_{i_j}$ in turn, each as many times as possible. Indeed, in the perfect basis of Lemma~\ref{lem:strings}, the maximal power of $e_{i_1}$ kills all summands except those with greatest first string entry. It sends the survivors to nonzero multiples of basis vectors with distinct remaining strings. No cancellation is possible, so repeating the argument gives the lexicographically greatest string.

\subhead{The last step of the filtration}
We use the regular theta basis of the \emph{base affine space} $U^-\backslash G$. Its homogeneous part of highest weight degree $\lambda$ is a basis of $V(\lambda)$ (Section~\ref{sec:flags}). The following result explains why taking the filtration degree of a theta vector usually gives the wrong answer for its string.

\begin{prop}\label{prop:top}
On a nonzero weight space every nonzero nonnegative real linear combination of regular theta vectors has filtration degree $h$. The lexicographically least string is the unique string of first degree $h$. Thus the theta basis is adapted to the filtration exactly when the weight multiplicity is one.
\end{prop}
\begin{proof}
The lifted word seed admits mutable reddening. By \cite[Theorem~7.2 and Proposition~9.2]{FeiTheta} the theta basis is normalized perfect for the pinned raising operators, and the matrices of these operators have nonnegative entries. On a factor of type $A_1$ this follows directly from the monomials in the two fundamental coordinates.

Write $\vartheta_a$ for the theta vector of string $a$ and $\vartheta_{\rm top}$ for the highest theta vector. In the expansion of $E^h$ the word $e_{i_N}^{a_N}\cdots e_{i_1}^{a_1}$ takes $\vartheta_a$ to $(\prod_j a_j!)\vartheta_{\rm top}$. Every other word contributes nonnegatively. Hence $E^h\vartheta_a=b_a\vartheta_{\rm top}$ with $b_a>0$. This proves the first assertion.

Let $a_0$ be the least string. Only multiples of $\vartheta_{a_0}$ can have this leading exponent. For $a>a_0$ the difference $\vartheta_a-(b_a/b_{a_0})\vartheta_{a_0}$ has leading exponent $a$ and lies in $F_{h-1}$. These differences form a basis of that hyperplane, which proves both remaining assertions.
\end{proof}

\section{The flag seed and its principal polynomials}\label{sec:flags}

The two degree tests of Section~\ref{sec:strings} refer to a highest weight and a candidate string. How do we read both from a degree $g$ on the flag seed? We will find one sequence of mutations, depending only on the reduced word, after which both are integral linear functions of the degree. We then express these functions as orders in the \emph{initial} letters. For each color the principal polynomials cancel in pairs, leaving a Laurent monomial for the total content of that color. To compare individual strings of bounded height, we need only one more function, the principal polynomial of a cluster monomial on the flag seed itself.

\subsection{The initial seed}

We use the right action of $G$ on the base affine space $U^-\backslash G$. On the open chart with representatives $t_0u$, where $t_0\in T$ and $u\in U$, the function corresponding to $v\in V(\lambda)$ is $t_0^\lambda f_v(u)$. We call $\lambda$ its \emph{highest weight degree}.

Let $s_i^{\rm W}$ denote the simple reflection and $w_j=s_{i_1}^{\rm W}\cdots s_{i_j}^{\rm W}$. For a fundamental weight $\omega$ let $\Delta_{\omega,w\omega}$ be the highest matrix coefficient of a pinned extremal vector of weight $w\omega$ in $V(\omega)$. We take as initial variables the lifted prefix minors of \cite[proof of Proposition~9.2]{FeiTheta},
\[ x_j=\Delta_{\omega_{i_j},w_j\omega_{i_j}}\quad(1\le j\le N), \qquad x_{p_i}=\Delta_{\omega_i,\omega_i}\quad(p_i=N+i). \]
Here $x_j$ denotes a minor, while $x_i(s)$ with an argument denotes a root subgroup element. Write $j^+$ and $j^-$ for the next and preceding occurrences of color $i_j$ in the word. Take $j^+=\infty$ if there is no successor. The mutable positions form the set $I=\{k:k^+<\infty\}$. In the row convention of \cite[\S1]{CT}, the rows of the extended exchange matrix at $k\in I$ are
\begin{equation}\label{eq:seed}
 B_{kj}=\begin{cases}
 1 & j=k^+,\\
 -1 & j^+=k,\\
 A_{i_j i_k} & k<j<k^+<j^+,\\
 -A_{i_j i_k} & j<k<j^+<k^+,\\
 0 & \text{otherwise},
 \end{cases}
 \qquad
 B_{k,p_i}=-\sum_{j:i_j=i}B_{kj}.
\end{equation}
The word part is the reduced-word rule after transposing the minors \cite[\S5.2]{FO}. To understand the columns $p_i$, observe that $x_{p_i}(t_0u)=t_0^{\omega_i}$. These frozen variables restrict to one on $U$, but their exponents record weight information. The formula for $B_{k,p_i}$ makes the two exchange monomials homogeneous of the same highest weight degree.

For a square completion, choose positive integers $d_i$ with $d_i A_{ji}=d_j A_{ij}$. Assign $d_i$ to every vertex of color $i$, including $p_i$. Skew-symmetrizability determines the entries opposite the specified rows. We set the entries between frozen vertices to zero. In the coefficient calculation each frozen vertex has a coefficient letter, and we never mutate there.

\subhead{Which matrix acts on the degrees?}
To read degrees we mutate the coefficient letters with $M=-B$, in accordance with \cite[(1.1)]{CT}. We call the principal pattern with top matrix $M$ the \emph{flag coefficient pattern}. The principal lift of the cluster variables themselves in \cite[\S1]{CT} has mutable top matrix $-B_{I,I}^{\mathsf T}$. Our $d_i$ symmetrize $M$ on the left. Within each component they are proportional to the reciprocals of the right symmetrizers in \cite{CT}.

Mutation in direction $k$ negates the $k$th row and column of $M$ and changes other entries by
\[ M'_{ij}=M_{ij}+\pP{M_{ik}}\pP{M_{kj}}-\pP{-M_{ik}}\pP{-M_{kj}}, \qquad [x]_+=\max(x,0). \]
It acts on the coefficients by
\begin{equation}\label{eq:y}
 Y'_k=Y_k^{-1},\qquad Y'_j=Y_jY_k^{\pP{M_{kj}}}(1+Y_k)^{-M_{kj}}\quad (j\ne k).
\end{equation}
Set $Y_j=t^{g_j}$. Since $\ord_t(1+Y_k)=\min(0,g_k)$, taking orders gives precisely the extended degree mutation
\[ g'_k=-g_k,\qquad g'_j=g_j+\pP{B_{kj}}g_k-B_{kj}\pP{g_k}\quad (j\ne k). \]
This rule applies on the whole lattice, including degrees that do not label regular functions.

\subsection{One sequence for all strings}

Read the word backwards. At position $s$ mutate successively at $s,s^+,(s^+)^+,\ldots$, stopping just before the last occurrence of the color. We call this part of the sequence the \emph{pass starting at $s$}. Write $W$ for the full sequence. A color occurring $m_i$ times contributes $0+1+\cdots+(m_i-1)=\binom{m_i}{2}$ mutations. Let $\pi$ reverse the mutable occurrences of each color separately.

We track two quantities for each cluster variable. Its leading exponent on the word chart occupies the first $N$ entries of a row, and its highest weight degree occupies the last $r$ entries. For a minor, restricting to $U$ gives the first quantity. In rational functions we extend the leading exponent by subtracting the leading exponent of the denominator from that of the numerator. This is well defined because leading exponents add on products. The initial rows form a square matrix $L$,
\begin{equation}\label{eq:L}
 L_j=(a^{(j)},\omega_{i_j}),\quad L_{p_i}=(0,\omega_i),\qquad
 a_k^{(j)}=
 \begin{cases}
 \langle\alpha_{i_k}^\vee,s_{i_{k+1}}^{\rm W}\cdots s_{i_j}^{\rm W}\omega_{i_j}\rangle & k\le j,\\
 0 & k>j .
 \end{cases}
\end{equation}
At each mutation $k$ along $W$ we will show that the exchange monomial with exponents $\pP{-B_{kj}}$ has the greater leading exponent. Accordingly, replace row $k$ by
\begin{equation}\label{eq:Lstep}
 L'_k=-L_k+\sum_j\pP{-B_{kj}}L_j
\end{equation}
using the current matrix $B$. Write $B_*,L_*,Y^*$ for the exchange matrix, the matrix of rows and the coefficient letters after $W$. When we express them in the initial chart, $L$ always means \eqref{eq:L}.

In a chart with variables $x$ and exchange matrix $B$, a function is \emph{pointed} at $g$ if it has the form $x^g F((x^{-B_{k,\bullet}})_{k\in I})$. Here $B_{k,\bullet}$ denotes row $k$, $x^g=\prod_j x_j^{g_j}$, and $F$ is a polynomial with constant term one. By \emph{regular theta functions} we mean the theta basis elements regular on $U^-\backslash G$, with the degree convention of \cite[\S1]{FeiTheta}.

\begin{prop}\label{prop:sweep}
The matrix $L_*$ is unimodular. The map from an initial degree $g$ to the pair
\begin{equation}\label{eq:decode}
 (a,\lambda)=(\ord_t Y^*)L_*
\end{equation}
is a piecewise linear bijection of the full lattices with integral coefficients. Here the orders form a row vector. For a regular theta function of initial degree $g$, the two entries of the pair are its leading exponent and highest weight degree. This conclusion holds for any homogeneous regular function pointed in the final chart at the degree transported from $g$. To invert the map, start with $(a,\lambda)L_*^{-1}$ and apply the tropical mutations in reverse order.
\end{prop}

\begin{proof}
For an initial minor, maximal raising on the extremal vector removes successive leftmost reflections. The simple root strings give \eqref{eq:L}. The word part is unit lower triangular, so $L$ is unimodular. To prove the formula for $L_*$, we compare the two monomials of each exchange along $W$. We will also see why the last chart gives the leading exponent of a pointed function.

\subhead{The exchange monomials}
For the current matrices write $R_k=B_{k,\bullet}L$. This row is the difference of the two rows attached to the exchange monomials at $k$, with the positive side of $B_{k,\bullet}$ taken first. Initially we have, with $\epsilon_k$ the coordinate row at word position $k$,
\begin{equation}\label{eq:moves}
 R_k=\epsilon_{k^+}-\epsilon_k\qquad (k\in I).
\end{equation}
Indeed the highest weight coordinates vanish by homogeneity. For $v=a^{(j)}$, the reflection formula gives
\[ v_l+\sum_{t>l} A_{i_l i_t}v_t=\ind_{\{l\le j,\ i_l=i_j\}} . \]
For the word part of $R_k$ the right side becomes $\sum_{j\ge l:\,i_j=i_l} B_{kj}$. Reading \eqref{eq:seed} from the end of the word, this sum is zero for $l>k^+$, one at $k^+$, $A_{i_l i_k}$ for $k<l<k^+$, and one at $k$. For $l<k$ the two crossings of color $i_l\ne i_k$ cancel whenever that color occurs between $k$ and $k^+$. For $i_l=i_k$ the two adjacent edges cancel instead. Substituting $\epsilon_{k^+}-\epsilon_k$ gives these same values, proving \eqref{eq:moves}.

Thus at the outset the negative side of every mutable row gives the greater exponent. More generally, whenever $R_k$ is lexicographically negative, the leading term in the exchange is unique and \eqref{eq:Lstep} follows. Substituting this rule into matrix mutation gives
\begin{equation}\label{eq:Rstep}
 R'_k=-R_k,\qquad R'_i=R_i+\pP{B_{ik}}R_k\quad(i\ne k,\ i\in I).
\end{equation}

\subhead{Why the sign persists}
Apply the row operations \eqref{eq:Rstep} to the identity matrix on $I$ and call the result $C$ at each stage. The corresponding rows of $R$ are then linear combinations of the initial rows with coefficients given by $C$. In a color with occurrences $c_1<\cdots<c_m$, represent the initial row at $c_j$ by the \emph{elementary interval} $[c_j,c_{j+1}]$ for $j<m$. A sum of successive intervals is their concatenation. By \eqref{eq:moves} the interval $[a,b]$ with $a<b$ represents $\epsilon_b-\epsilon_a$, which is lexicographically negative.

We claim that the row used at $c_j$ during the pass starting at $c_h$ is $[c_h,c_{m+h-j}]$ for $h\le j<m$. More precisely, for $h<m$ the rows at the beginning of this pass are
\[
 C_{c_j}=
 \begin{cases}
 {[c_j,c_{j+1}]} & j<h,\\
 {[c_h,c_m]} & j=h,\\
 -[c_{m+h-j},c_{m+h-j+1}] & h<j<m.
 \end{cases}
\]
At each step the positive entries in the mutable part of column $c_j$ of $B$ are precisely ones at the immediate neighbors of $c_j$ along its color, when present. Thus only these neighbors receive the interval used in the mutation.

We prove both assertions by induction. Write $B^0$ for the initial exchange matrix. The current mutable matrix is $C B^0_{I,I} C^{\mathsf T}$. Indeed this identity holds initially and persists at a mutation having the asserted positive entries, since the vertices at these entries have equal symmetrizing integers.

First consider one color alone. The initial mutable matrix of this color is the path with $B_{c_j,c_{j+1}}=1$. For $m\ge2$, its first nonempty pass starts at $c_{m-1}$ with all intervals elementary. At the beginning of the pass from $c_h$, the arrows of the path point towards $c_h$. Mutating the successive sinks reverses their incident arrows. At the step $c_j$ with $j<m-1$, the right neighbor carries $-[c_{m+h-j-1},c_{m+h-j}]$. Adding $[c_h,c_{m+h-j}]$ leaves $[c_h,c_{m+h-j-1}]$, the required next interval.

At the first step the left neighbor, if present, acquires $[c_{h-1},c_m]$. At each later step the left neighbor carries the negative of the preceding interval. Adding the new interval leaves the negative of one elementary interval. Negating $[c_h,c_{h+1}]$ at the last step gives the claimed arrangement for the next pass.

It remains to see that a pass leaves the other colors unchanged. For different colors the pairing of a row interval $[a,b]$ and a column interval $[u,v]$ in $B^0_{I,I}$ is the corresponding Cartan entry times
$\ind_{a<u<b}-\ind_{a<v<b}$. This follows for elementary intervals from \eqref{eq:seed}, and the formula is additive under concatenation in either interval. At the beginning of a pass from $s$, the intervals of any other color are positive elementary intervals before $s$, at most one positive interval straddling $s$, and negative elementary intervals after $s$. Pairing these rows with the column interval $[s,c_{m+h-j}]$ gives nonpositive entries. Indeed, intervals before $s$ contribute zero. A straddling interval contains $s$, so its indicator difference is nonnegative. An interval after $s$ omits $s$ and carries a minus sign, again giving a nonnegative difference after the sign is included. The off-diagonal Cartan entry is nonpositive in each case. Thus \eqref{eq:Rstep} leaves these colors unchanged, completing the induction.

\subhead{The final chart}
Every row used is a positive interval, so \eqref{eq:Lstep} holds throughout. At the end the elementary intervals are negated and reversed within each color. Consequently
\begin{equation}\label{eq:finalmoves}
 (B_*L_*)_{\pi(k),*}=\epsilon_k-\epsilon_{k^+}\qquad(k\in I).
\end{equation}
Each change \eqref{eq:Lstep} preserves unimodularity. This and the involutivity of tropical mutation prove the lattice assertion.

Now let $g^*=\ord_t Y^*$ be the transported degree. In a function pointed at $g^*$, each factor $x^{-(B_*)_{\pi(k),\bullet}}$ in the correction polynomial changes the exponent by $\epsilon_{k^+}-\epsilon_k$ according to \eqref{eq:finalmoves}. This strictly decreases the leading exponent and preserves the highest weight degree. Only the constant term contributes at the greatest exponent, so the required pair is $g^*L_*$. Regular theta functions have this pointedness by \cite[\S1]{FeiTheta}. The perfect basis statement \cite[Proposition~9.2]{FeiTheta} and Lemma~\ref{lem:strings} therefore identify their labels with all the occurring strings. The lattice bijection itself applies to arbitrary pairs $(a,\lambda)$.
\end{proof}

\subhead{Which pairs occur?}
Write $\mathcal S$ for the \emph{string monoid} of pairs $(\lambda,a)$ with $a$ occurring in $V(\lambda)$. It consists of all integral points of a rational polyhedral cone. Indeed $a$ lies in the string cone for $\iw$, $\lambda$ is dominant and
\begin{equation}\label{eq:highcuts}
 a_j+\sum_{k>j} A_{i_j i_k}a_k\le\lambda_{i_j}\qquad(1\le j\le N).
\end{equation}
These conditions are necessary and sufficient by the string polytope theorem \cite{Lit} and \cite[Theorems~2.8 and~3.10]{BZ}, with $I=\varnothing$. Equivalently, in \cite[Theorem~11.1]{FeiTheta} the terminal point for a longest word is the highest monomial $\prod_i x_{p_i}^{\lambda_i}$, so keeping that point records exactly $\lambda$. A factor of type $A_1$ contributes the inequalities $0\le a_j\le\lambda_{i_j}$.

For a candidate decoded from $g$ we can test the string cone directly in the initial seed. If $j_1<\cdots<j_d$ are all positions of a color, require
\[ \sum_{b=u}^d g_{j_b}\ge0\qquad(1\le u\le d) \]
for every color. Together with dominance and \eqref{eq:highcuts}, these inequalities characterize occurrence. Indeed, the minimum of these suffix sums is the order along the terminal minor $x_{j_d}$ by \cite[Theorem~5.6]{Sch}. The path calculation there uses the word part of $-B$ and is unaffected by the highest minors. Thus the inequalities are necessary. Conversely, if they hold, the localized theta function of degree $g$ becomes regular after multiplication by sufficiently large powers of the highest minors alone \cite[\S1]{FeiTheta}. These frozen shifts add to the highest weight degree and leave $a$ unchanged by \eqref{eq:decode}. Hence $a$ belongs to the string cone, and \eqref{eq:highcuts} gives occurrence in the original degree.

\subsection{Telescoping in the initial letters}

The sweep $W$ gives the string and the highest weight by taking orders. We now express the corresponding functions in the initial letters, before taking orders. The point is that all the nonmonomial factors will belong to one cluster.

For a column $v$ write $Y^v=\prod_jY_j^{v_j}$. Start the principal pattern of $M$ with $\binom{M}{\mathrm{Id}}$ and set the initial cluster variables to one. For $k\in I$ let $\Phi_k$ be the principal polynomial at position $\pi(k)$ after $W$. Set $\Phi_j=1$ for a last occurrence and $\Phi_{j^-}=1$ if $j$ has no predecessor.

\begin{prop}\label{prop:tel}
The following identities hold before taking orders, where $\bullet$ marks a full column.
\begin{align}
 S_j&:=(Y^*)^{(L_*)_{\bullet j}}
      =Y^{L_{\bullet j}}\Phi_{j^-}/\Phi_j,\qquad
 \Lambda_i:=(Y^*)^{(L_*)_{\bullet p_i}}=Y^{L_{\bullet p_i}},\label{eq:S}\\
 \Gamma_i&:=\prod_{j:i_j=i}S_j=Y^{\sum_{j:i_j=i} L_{\bullet j}}.\label{eq:G}
\end{align}
The orders of $S_j,\Lambda_i,\Gamma_i$ are $a_j,\lambda_i,\gamma_i$, respectively.
\end{prop}
\begin{proof}
Write $C^{\rm pr}$ for the bottom matrix in the principal pattern and $F_l$ for the current principal polynomials. The current coefficient at $j$ is
$Y^{C^{\rm pr}_{\bullet j}}\prod_l F_l^{M_{lj}}$ with the current $M$ \cite[Proposition~3.9]{FZ}. We compute the exponents of the initial letters and of the principal polynomials separately.

The principal column about to be used is nonnegative at every step. Indeed, on mutable positions these columns are the transposes of the interval rows in Proposition~\ref{prop:sweep}. To see this inductively, the current interval is positive and the principal rows indexed by frozen vertices stay zero on mutable columns. Thus mutation negates column $k$ and adds $\pP{M_{kj}}$ times its old value to column $j\ne k$. On mutable positions $\pP{M_{kj}}=\pP{B_{jk}}$, since every positive entry connects vertices of the same color. This is precisely the interval update.

On the full set of positions, the column operations on $C^{\rm pr}$ undo the row operation \eqref{eq:Lstep} on the current matrix of leading exponents and weights. Hence $C^{\rm pr}L_{\rm current}$ always equals the initial matrix $L$. This gives the exponents of the initial letters in \eqref{eq:S}.

The exponents of the final principal polynomials in the same products form the matrix $M_*L_*=-B_*L_*$. The polynomials at frozen vertices are one. By \eqref{eq:finalmoves}, each $\Phi_k$ occurs once in the denominator of $S_k$ and once in the numerator of $S_{k^+}$. This proves \eqref{eq:S}. Multiplying along each color cancels every such factor and proves \eqref{eq:G}. The orders follow from \eqref{eq:decode}.
\end{proof}

\subhead{One cluster monomial for all comparisons}
At a fixed height bound $H$, we can compare the string $a$ with every candidate $b$ using one function. Let $p=H+1$, $\ell_j=p^{N-j}$, $\ell(b)=\sum_j\ell_j b_j$ and $S=\prod_j S_j^{\ell_j}$. Since each entry is at most $H$, comparing these integers gives the lexicographic order of the strings. For $H=0$ there is only one candidate. The order of $S$ is $\ell(a)$, and collecting the factors in \eqref{eq:S} gives
\begin{equation}\label{eq:Sone}
 S^{-1}=Y^{-\sum_j\ell_j L_{\bullet j}}\Phi,\qquad
 \Phi=\prod_{k\in I}\Phi_k^{\ell_k-\ell_{k^+}} .
\end{equation}
The powers $\ell_k-\ell_{k^+}$ are nonnegative, and the factors $\Phi_k$ all belong to the cluster reached by $W$. Thus $\Phi$ is the principal polynomial of a single cluster monomial. In particular $t^{\ell(b)}S^{-1}$ has order $\ell(b)-\ell(a)$ for every $b$. This is the comparison we will use in Section~\ref{sec:rank}.

\subsection{All weights in type \texorpdfstring{$A_2$}{A2}}\label{sec:small}

For the word $121$ there is just one mutable position. The sweep consists of one mutation, giving $\Phi_1=1+Y_1$. From \eqref{eq:L} and \eqref{eq:S} we get
\[ S_1=\frac{Y_1Y_2}{1+Y_1},\qquad S_2=Y_2Y_3,\qquad S_3=Y_3(1+Y_1). \]
We see the cancellation in $\Gamma_1=S_1S_3=Y_1Y_2Y_3$, whereas $\Gamma_2=S_2$. The highest weight is read from $\Lambda_1=Y_1Y_3Y_4$ and $\Lambda_2=Y_2Y_5$. In this case the same mutation suffices to compute the first degree at \emph{every} height.

Write $X=u_{12}$, $Y=u_{23}$ and $Z=u_{13}$ on the upper unitriangular group of $\mathrm{SL}_3$. Here $Y$ without an index is a matrix entry. For fixed $\lambda,\gamma$ let
\[ L=\pP{\gamma_2-\lambda_2},\quad R=\pP{\gamma_1-\lambda_1}, \quad P=\gamma_1-L-R,\quad Q=\gamma_2-L-R,\quad k=\min(P,Q). \]

\begin{prop}\label{prop:A2}
The weight occurs precisely when $k\ge0$. In that case the strings and first degrees are
\begin{equation}\label{eq:A2}
 a=(\gamma_1-L-j,\gamma_2,L+j),\qquad
 c_\lambda(a)=h-k+j=\max(\gamma_1,\gamma_2)+R+a_3,\qquad 0\le j\le k.
\end{equation}
Consequently $K_{\lambda,\mu}(q)=q^{h-k}(1+q+\cdots+q^k)$, and on the occurring labels
\[ c_\lambda(a)=\ord_t\left( S_3\,\frac{\Gamma_1\Gamma_2}{\Gamma_1+\Gamma_2} \frac{\Gamma_1}{\Gamma_1+\Lambda_1}\right). \]
\end{prop}
\begin{proof}
A polynomial of content $\gamma$ is a linear combination of $X^{\gamma_1-m}Y^{\gamma_2-m}Z^m$. Left multiplication by $x_2(z)$ translates $Y$ and fixes $X,Z$. The degree bound in color two therefore requires divisibility by $Z^L$. In the coordinates $X,Y,XY-Z$, left multiplication by $x_1(z)$ translates $X$ and fixes the other two. The bound in color one requires divisibility by $(XY-Z)^R$. These two factors are coprime, so we may divide out their product. The remaining polynomial has content $(P,Q)$ and exists nontrivially precisely when $k\ge0$.

Write $D=XY-2Z$. A basis of the required space is
\[ f_m=Z^L(XY-Z)^R X^{P-m}Y^{Q-m}D^m,\qquad 0\le m\le k, \]
by triangular expansion in $Z$. Right multiplication by $\exp(zE)$ replaces $(X,Y,Z)$ by $(X+z,Y+z,Z+zX+z^2/2)$. Thus both $Z$ and $XY-Z$ have degree two in $z$, but their difference $D$ becomes $D+z(Y-X)$. It follows that $f_m$ has degree $h-m$ in this translation. Since these degrees are distinct, $F_{h-k+j}$ is spanned by the $f_m$ with $k-j\le m\le k$.

On the word chart we have $X=s_1+s_3$, $Y=s_2$, $Z=s_2s_3$. Dividing the last span by the common factor
\[ s_2^{\gamma_2}s_3^L s_1^R (s_1+s_3)^{P-k}(s_1-s_3)^{k-j} \]
leaves all degree-$j$ homogeneous polynomials in the two independent linear forms $s_1+s_3,s_1-s_3$. A monomial basis is therefore $s_1^{j-l}s_3^l$ for $0\le l\le j$. Restoring the common factor, we find exactly one new leading exponent at this step, the one with last entry $L+j$. This proves \eqref{eq:A2}.

For the cluster formula, the two fractions in the proposition have orders $\max(\gamma_1,\gamma_2)$ and $\gamma_1-\min(\gamma_1,\lambda_1)=R$. As $\ord_t S_3=a_3$, the product has the required order.
\end{proof}

\subhead{Cancellation at weight zero}
In the adjoint representation of the introduction, $\lambda=\gamma=(1,1)$, with $\lambda$ in fundamental coordinates and $\gamma$ in simple root coordinates. The zero weight space is spanned by $XY-Z$ and $Z$. Right translation by $x_1(z)$ fixes $Z$ and adds $zY$ to $XY-Z$. Right translation by $x_2(z)$ fixes $XY-Z$ and adds $zX$ to $Z$. Thus $\ker e_1$ and $\ker e_2$ in this weight space are the lines spanned by $Z$ and $XY-Z$, respectively. Each kernel is spanned by a subset of any perfect basis, so the two zero-weight basis vectors must lie on these lines. Both have degree two.

On the word chart, $XY-Z=s_1s_2$ and $Z=s_2s_3$. The smaller string $(0,1,1)$ first occurs in degree two, as in Proposition~\ref{prop:top}. The cluster formula gives $1+\ord_t S_3$ in both cases, so it distinguishes the two strings by their last entry. For the candidate $(1,1,0)$, Theorem~\ref{thm:marked} therefore gives the lowest coefficient
\[ 1+w\big(X_1X_2 q(1+z)+X_2X_3 q^2\big). \]
Here the $X_j$ are the independent markers of the theorem.

\section{Realizing positive expressions by mutations}\label{sec:exchange}

The flag seed has already supplied the functions needed to read the string, weight and content. We now explain how to perform a positive calculation with these functions \emph{inside one cluster pattern}. Products and quotients can be kept as Laurent monomials. The essential step is to add two such monomials without losing the variables we still need. We do this by mutating at a new vertex.

For a skew-symmetrizable matrix $M$ of size $m$, we use the extended matrix $\widetilde M=\binom{M}{\mathrm{Id}}$ with frozen variables $y_i$ indexed by the bottom $m$ rows. Set the initial mutable variables to one. At a mutation $k$ the current principal polynomials satisfy
\[ F'_kF_k=\prod_j Z_j^{\pP{\widetilde M_{jk}}} +\prod_j Z_j^{\pP{-\widetilde M_{jk}}}, \qquad Z=(F_1,\ldots,F_m,y_1,\ldots,y_m), \]
where $\widetilde M$ now denotes the current matrix. Only the variable at $k$ changes. We use polynomiality, positivity and sign coherence for principal coefficients \cite{FZ,GHKK}. In expressions evaluated after the substitutions, positivity implies
$\ord_t(A+B)=\min(\ord_t A,\ord_t B)$, even on a tie.

\subsection{One mutation for each addition}

To prescribe the next exchange we work backwards. We choose a column at the seed where the sum should appear, then undo the preceding mutations to find the initial extension. In the following lemma $F^v$ denotes $\prod_iF_i^{v_i}$.

\begin{lemma}\label{lem:column}
Suppose a mutation sequence gives principal polynomials $F=(F_i)$. For an integer column $v$ and a Laurent monomial $L_0$ in the initial coefficients and parameters, we can adjoin a vertex whose ordinary coefficient after this sequence is $L_0 F^v$. Mutating there gives the principal polynomial
\begin{equation}\label{eq:column}
 F_{\rm new}=F^{[-v]_+}+L_0 F^{[v]_+}.
\end{equation}
Brackets on vectors act componentwise. One can prescribe several such columns at the same time so that the new mutations commute.
\end{lemma}

\begin{proof}
At the final seed we append the column $v$ and the row $-v^{\mathsf T}D$ on the existing vertices, where $D$ is a positive integral diagonal symmetrizer of the old matrix. Give the new vertex symmetrizing integer one. For multiple vertices use zero entries between them. Undo the old word by ordinary matrix mutation on this square matrix. This specifies the initial extension.

Now start its principal pattern and run the old word. Each new principal row is zero on old columns throughout, and all new top variables still equal one. Thus the old principal polynomials agree with the original calculation. After these mutations the new principal column has entry one in its own bottom row and zero in the other new bottom rows. Its entries $c_i$ on the old bottom rows are nonnegative by sign coherence \cite[Corollary~5.5]{GHKK}. Prescribe the initial coefficient of the new vertex to be $L_0\prod_i y_i^{-c_i}$, substituting the already prescribed old monomials. The exchange ratio is $L_0 F^v$ by \cite[Proposition~3.9]{FZ}. The exchange relation gives \eqref{eq:column} and the zero entries give commutation.
\end{proof}

\begin{prop}\label{prop:program}
Suppose we compute a positive rational expression by a circuit with $s$ binary additions, starting from Laurent monomials and principal polynomials of a common cluster. The calculation may reuse any earlier expression. Starting from that cluster, $s$ further mutations realize the expression as the ordinary coefficient at an unmutated vertex. Starting from two disjoint copies of the cluster, $2s+2$ further mutations realize the expression as a quotient of compatible principal polynomials. The last two mutations commute.
\end{prop}

\begin{proof}
We represent each intermediate quantity by a Laurent monomial in the initial variables and the current principal polynomials. Products, quotients and integer powers require no mutation. For a sum $L_1 F^a+L_2 F^b$ we use Lemma~\ref{lem:column} with $v=b-a$ and $L_0=L_2/L_1$. Factoring out the common Laurent monomial gives
\[ L_1F^a+L_2F^b=L_1F^{\min(a,b)}\bigl(F^{[-v]_+}+L_0F^{[v]_+}\bigr)=L_1F^{\min(a,b)}F_{\rm new}, \]
where the minimum is componentwise. All previous variables are still present. At the end the result has the form $L_0F^v$, so the first assertion follows from the lemma.

For the quotient we run the same calculation on two disjoint copies with identical substitutions. Write $u=[v]_+$ and $u'=[-v]_+$. At two fresh vertices prescribe columns $(u,-u)$ and $(u',-u')$ with monomials $L_0$ and $L_0^{-1}$. After identifying the initial coefficients the two polynomials are $(1+L_0)F^u$ and $(1+L_0^{-1})F^{u'}$. Their quotient is $L_0F^v$.
\end{proof}

If we start with monomials alone, we may take the initial mutable set to be empty. For example, one addition per step of \eqref{eq:y} reproduces the coefficient mutations on auxiliary vertices. Taking the direct sum with the original matrix then works for either principal pattern of Section~\ref{sec:flags}.

\subsection{Orders and lowest coefficients}

If only the order matters, we can often avoid the second copy. Suppose $\ord_t(L_0F^v)\le C$ for a nonnegative integer $C$. Every principal polynomial has constant term one before the substitutions, so $\ord_t F_i\le0$ under the monomial substitutions. In particular $\ord_t(L_0F^{[v]_+})=\ord_t(L_0F^v)+\ord_t F^{[-v]_+}\le C$. Thus the second summand in both numerator and denominator below has nonpositive order. Consequently
\begin{equation}\label{eq:bound}
 \ord_t\frac{1+t^{-C}L_0 F^{[v]_+}}{1+t^{-C} F^{[-v]_+}}
     =\ord_t(L_0F^v).
\end{equation}
This pair uses two commuting columns with nonnegative entries.

For a lowest coefficient, a tie can change the answer. For instance $1+t^0$ has order zero and lowest coefficient two. We will arrange that a tie contributes a multiplicity only when we intend to count it.

\begin{lemma}\label{lem:marked}
Call a quantity \emph{monic at lowest order} if its lowest coefficient in $t$ is one. Start with principal polynomials from one cluster, independent of the markers and monic at lowest order. Before introducing markers, allow positive rational operations in which every addition compares distinct orders. Then allow sums and products with markers and division only by quantities formed before the markers. If the resulting expression $R$ has nonnegative order, one mutation per addition and one final mutation give a principal polynomial $P$ satisfying
\[ \lc_t P=1+[t^0]R, \]
where $[t^0]R$ is the constant term at $t=0$.
\end{lemma}
\begin{proof}
Use the sum construction of Proposition~\ref{prop:program}. Before markers appear, every new polynomial is monic at lowest order, since the summands have distinct orders and the common factor is monic at lowest order. After markers appear, all exponents on polynomials created in this second part stay nonnegative. This follows from the componentwise minimum rule and the restriction on division. Thus when $R=L_0 F^v$, the factor $F^{[-v]_+}$ is monic at lowest order. A last application of \eqref{eq:column} gives $P=F^{[-v]_+}(1+R)$. This proves the formula, including when $R$ has positive order.
\end{proof}

\subhead{Strict comparisons}

For the preliminary calculations in Lemma~\ref{lem:marked} we need a way to take a minimum even when the two orders agree. We call an addition \emph{strict} when the two summands have distinct orders. Suppose $A,B$ are monic at lowest order and their orders are integers. Define
\begin{equation}\label{eq:min}
 \mathcal M(A,B)=\frac{A+B R}{1+R},\qquad R=t(B/A)^2 .
\end{equation}
If $\ord_t(B/A)\ge0$, the terms $A$ and $1$ have smaller order in their respective sums. If $\ord_t(B/A)\le-1$, the terms $BR$ and $R$ have smaller order. Hence both additions are strict, and $\mathcal M(A,B)$ is monic at lowest order with order $\min(\ord_t A,\ord_t B)$. We can therefore evaluate any integral piecewise linear calculation given by addition, subtraction and minima of integral orders, with constants supplied by powers of $t$. Maxima follow by negating minima.

Replacing each addition in a positive circuit by \eqref{eq:min} preserves all orders and at most doubles the number of additions. In particular, we can use the known matrices of \eqref{eq:y} to read $a_j,\lambda_i,\gamma_i$ by strict comparisons on an extension, even if the original flag exchanges give ties.

\subsection{Recovering the initial seed}\label{sec:triangular}

Lemma~\ref{lem:column} prescribes a column at the time of use. The next formula recovers the initial seed directly from all these columns. It applies to calculations starting from monomials in which we mutate each auxiliary vertex once. Number the vertices in mutation order and let $V=(v_{ij})$ be strictly upper triangular. For $i<j$, prescribe the entry $v_{ij}$ immediately before mutation $j$, so that the desired exchange is
\[ F_j=\prod_{i<j}F_i^{[-v_{ij}]_+}+L_j\prod_{i<j}F_i^{[v_{ij}]_+} \]
for given Laurent monomials $L_j$. Write $U_\pm=[\pm U]_+$ entrywise. The entries just before mutation $i$ form a strictly upper triangular matrix $T$. We compute them from $T=-V+V_+T_+-V_-T_-$, solving each column $j$ in the order $i=j-1,\ldots,1$. Set $P=I-T_+$ and $Q=I-T_-$.

\begin{prop}\label{prop:initial}
The required initial exchange matrix and coefficient substitutions on the auxiliary sites are
\[ M=P^{\mathsf T}Q-Q^{\mathsf T}P,\qquad y_j=L_j\prod_{i<j}L_i^{-[T_{ij}]_+}. \]
In particular two columns of $T$ suffice to compute any one entry of $M$.
\end{prop}

For instance, take $v_{12}=1$, $v_{13}=0$ and $v_{23}=-1$. Then $(T_{12},T_{13},T_{23})=(-1,1,1)$, whereas $(M_{12},M_{13},M_{23})=(-1,1,0)$. With $y_1=L_1$, $y_2=L_2$ and $y_3=L_3/(L_1L_2)$ we obtain
\[ F_1=1+L_1,\qquad F_2=1+L_2F_1,\qquad F_3=F_2+L_3. \]

The same calculation applies if we leave the last few vertices unmutated. Give their prescribed columns zero entries on one another. After all preceding mutations the ordinary coefficients are $L_j\prod_{i<j}F_i^{v_{ij}}$ by Lemma~\ref{lem:column}.

\subsection{Size of the extension}\label{sec:size}

Counting one mutation per addition would give a misleading estimate if the exchange matrix required exponentially many bits to write down. We encode matrix entries, integer powers and monomial exponents in binary.

\begin{lemma}\label{lem:size}
For a fixed starting matrix and fixed initial word of mutations, we can compute the extensions and substitutions of Proposition~\ref{prop:program} and Lemma~\ref{lem:marked} in time polynomial in the bit size of the circuit.
\end{lemma}

We prove Proposition~\ref{prop:initial} and Lemma~\ref{lem:size} in Appendix~\ref{sec:extensionproofs}.

\section{First degrees and leading monomials of prescribed strings}\label{sec:rank}

We prove Theorems~\ref{thm:one} and~\ref{thm:marked}. The main point is that the first degree can be recovered by imposing a single additional linear equation. We first explain which equation to use. We then show how two compatible cluster variables can compare its effect at all filtration degrees simultaneously.

\subsection{The coefficient that detects a string}\label{sec:rows}

Fix a candidate $a$ of content $\gamma$. Let $C_b(v)$ be the coefficient of $s^b$ in $f_v(x_{\iw}(s))$. On $F_d(\lambda,\mu)$ impose the equations $C_b=0$ for $b>a$ in lexicographic order. The remaining vectors have leading exponent at most $a$. Imposing $C_a=0$ as well cuts the dimension by one precisely when some vector in $F_d$ has leading exponent $a$. Thus the two ranks differ by $\ind_{\{c_\lambda(a)\le d\}}$. For an occurring string the first $d$ for which the extra row increases the rank is $c_\lambda(a)$. For an absent string it never increases the rank.

\subhead{The adjoint example}
Write $b^+=(1,1,0)$ and $b^-=(0,1,1)$. In the ordered basis $XY-Z,Z$ of Section~\ref{sec:small}, their coefficient rows are $C_+=(1,0)$ and $C_-=(0,1)$. The degree-one condition has row $(1,1)$. On its kernel $C_+$ can be nonzero, but imposing its vanishing leaves no vector on which to test $C_-$. Thus the smaller string first occurs in degree two.

\subhead{The rows for general weights}
We want one pair of polynomials for every $\lambda$ and $a$ in the range of Theorem~\ref{thm:one}. We therefore prepare the following rows for each content in $\mathcal D=\{\eta\in\NN^r:|\eta|\le H\}$, where $|\eta|=\sum_i\eta_i$. In the root-coordinate monomial basis of $\mathcal P_\eta$ each row is a linear functional of a polynomial $f$. We write $[z^k]$ for coefficient extraction.
\begin{enumerate}[label=\textup{(\roman*)}]
\item For $1\le k\le\eta_i$, $D_{ik}$ is the list of functionals that extract the coefficients in $u$ of $[z^k]f(x_i(z)u)$.
\item For $1\le k\le|\eta|$, $J_k$ is the analogous list for $[z^k]f(u\exp(zE))$.
\item For $b\in\NN^N$ of content $\eta$ the single row $C_b$ takes the coefficient of $s^b$ in $f(x_\iw(s))$.
\end{enumerate}
Equivalently, we can work in the coordinates of Section~\ref{sec:moment}, taking for $J_k$ the coordinate functionals of monomials of ordinary degree $k$. On the space satisfying the first tests, vanishing of all $J_k$ with $k>d$ gives the same filtration by Proposition~\ref{prop:moment}. We may omit zero rows in the first two lists. Each $C_b$ is nonzero on $\mathcal P_\eta$. Indeed, $\prod_i X_{\alpha_i}^{\eta_i}$ restricts to $\prod_i(\sum_{j:i_j=i}s_j)^{\eta_i}$ in the word coordinates.

These matrices depend on $H$, the type and the word. The weight, the candidate and the step of the filtration determine only which rows to use. In particular all linear algebra involving signs can be done before we evaluate the positive expressions. We give the size estimates in Appendix~\ref{sec:rowbounds}.

\subsection{Two ranks at every degree}

Recall from Section~\ref{sec:flags} that $p=H+1$ and that for $H>0$ the integer $\ell(b)$ has base-$p$ digits $b_1,\ldots,b_N$. When $H=0$ the only candidate is zero. Write $\mathcal B_\eta$ for the candidates of content $\eta$. For $0\le d\le H$ and $\sigma=0,1$ take the rows indicated below. We will use their weights to sum the ranks over $d$.

\begin{center}
\begin{tabular}{@{}lll@{}}
\toprule
Rows included & Condition & Weight of each row\\
\midrule
$D_{ik}$ & $k>\lambda_i$ & $p$\\
$C_b$    & $\ell(b)\ge\ell(a)+\sigma$ & $p$\\
$J_k$    & $k>d$ & $k$\\
\bottomrule
\end{tabular}
\end{center}

Let $r_{\eta,\sigma}(d)$ be the rank of these rows. We refer to the two choices of $\sigma$ as \emph{cuts}. For $\eta=\gamma$, cut zero excludes the leading exponent $a$ and cut one allows it. For every other content they impose identical conditions.

\begin{lemma}\label{lem:diff}
For $0\le d<p$ we have
\[ \sum_{\eta\in\mathcal D}\big(r_{\eta,0}(d)-r_{\eta,1}(d)\big) =\ind_{\{\widehat c_\lambda(a)\le d\}} . \]
\end{lemma}
\begin{proof}
The integer $\ell(b)$ determines $b$ at height at most $H$. Hence the only extra row in cut zero is $C_a$ at $\eta=\gamma$. It increases rank exactly when it is nonzero on the common kernel for cut one. By Lemma~\ref{lem:tests} this kernel consists of the polynomials of vectors in $F_d(\lambda,\mu)$ whose coefficients at all word exponents greater than $a$ vanish. Nonvanishing of $C_a$ on that kernel is precisely the condition in \eqref{eq:first}.
\end{proof}

\subhead{Summing the ranks}
Call a $D$ or $C$ row \emph{active} if it passes the test in the table. We allow all active $D,C$ rows and all $J$ rows. The rows counted by $r_{\eta,\sigma}(d)$ are exactly the allowed rows of weight greater than $d$. Thus the weight of a row counts the filtration steps at which it is used. For a set $I_0$ of rows let $w(I_0)$ be its total weight. Write $W_{\eta,\sigma}$ for the maximum weight of an independent set of allowed rows. We distinguish proportional rows by their indices.

\begin{lemma}\label{lem:greedy}
There is a list $\mathcal I_\eta$ of independent sets containing an allowed set of maximum weight for every $\lambda,a,\sigma$. At fixed type we can construct the list in time polynomial in $H+1$. Moreover,
\begin{equation}\label{eq:greedy}
 W_{\eta,\sigma}=\sum_{d=0}^{p-1}r_{\eta,\sigma}(d).
\end{equation}
\end{lemma}
\begin{proof}
Order the allowed rows by decreasing weight and accept a row whenever independence is preserved. After all rows of weight greater than $d$ have been considered, the accepted rows among them are a basis of their span. Thus the number of accepted rows above each threshold is the maximum possible, simultaneously for all $d$. Summing these counts gives \eqref{eq:greedy}, the weighted greedy rule for a linear matroid \cite{Edmonds}.

For each tuple of integers $0\le n_i\le\eta_i$, run this rule first on the $D_{ik}$ rows with $k>n_i$ in a fixed order. Taking $n_i=\min(\lambda_i,\eta_i)$ gives the active $D$ rows for any $\lambda$. Continue with the $C$ rows in decreasing lexicographic order. For each prefix of the $C$ rows, including the empty one, complete the accepted set greedily with $J$ rows in order of decreasing weight. The active $C$ rows always form a prefix, so the list of completions suffices for both cuts. Before removing repetitions its size is at most $(1+|\mathcal B_\eta|)\prod_i(1+\eta_i)$.
The bit estimates in Appendix~\ref{sec:rowbounds} complete the proof.
\end{proof}

Summing \eqref{eq:greedy} and applying Lemma~\ref{lem:diff} gives
\begin{equation}\label{eq:profit}
 \sum_{\eta\in\mathcal D}(W_{\eta,0}-W_{\eta,1})=p-\widehat c_\lambda(a).
\end{equation}

\subhead{The two cuts for $\mathrm{SL}_3$}
Take $H=2$ and $\lambda=\gamma=(1,1)$ in fundamental and simple root coordinates, respectively. The $D$ conditions are vacuous for this content. Up to scaling, $J_2$ consists of $(1,1)$ and $J_1$ consists of $(1,0)$ and $(0,1)$. For brevity write $r_\sigma$ and $W_\sigma$ at $\eta=\gamma$. The three possible sets of active $C$ rows give the following ranks.
\begin{center}
\begin{tabular}{@{}llcr@{}}
\toprule
Active $C$ rows & $(a,\sigma)$ & $(r_\sigma(0),r_\sigma(1),r_\sigma(2))$ & $W_\sigma$\\
\midrule
None & $(b^+,1)$ & $(2,1,0)$ & $3$\\
$C_+$ & $(b^+,0)$ or $(b^-,1)$ & $(2,2,1)$ & $5$\\
$C_+,C_-$ & $(b^-,0)$ & $(2,2,2)$ & $6$\\
\bottomrule
\end{tabular}
\end{center}
In the middle line we take $C_+$ of weight three and the independent row of $J_2$ of weight two. Formula~\eqref{eq:profit} gives $3-(5-3)=1$ for $b^+$ and $3-(6-5)=2$ for $b^-$. We next realize these subtractions by taking the order of a quotient.

\subsection{From ranks to compatible cluster variables}\label{sec:pair}

We need a positive expression in which a maximum becomes a minimum of orders. A set of weight $w$ should contribute a term of order $-w$, provided all its rows are allowed. The following comparison factors let us penalize every selected inactive row by at least $p$, the largest weight of a row.
\begin{equation}\label{eq:compare}
 A^D_{ik}=1+t^{k-1}\Lambda_i^{-1},\qquad
 A^C_{b,\sigma}=1+t^{\ell(b)-\sigma}S^{-1}.
\end{equation}

Indeed, the orders of $\Lambda_i$ and $S$ are $\lambda_i$ and $\ell(a)$ by Proposition~\ref{prop:tel}. Each comparison has order zero for an active row and at most $-1$ otherwise. By \eqref{eq:Sone}, $S^{-1}$ is an initial monomial times $\Phi$, with nonnegative exponents on all the principal polynomials in $\Phi$. Thus Lemma~\ref{lem:column} realizes the comparisons by commuting mutations.

For a fixed content $\eta$, let $\mathcal T_\eta$ index all $D$ rows and two copies of each $C$ row, one for each cut. Let $A_e$ denote the corresponding comparison factor. For $I_0\in\mathcal I_\eta$, let $T_\sigma(I_0)$ consist of its $D$ rows and the copy of its $C$ rows for cut $\sigma$. The $J$ rows need no comparison.

A factor $A_e^{-p}$ on a selected row would give exactly the required penalty. To avoid negative powers, we multiply each term by the same product $\prod_{e\in\mathcal T_\eta}A_e^p$. The two copies of the $C$ rows make this product independent of the cut. Only the factors outside the selected set remain, giving
\begin{equation}\label{eq:Z}
 Z_{\eta,\sigma}=1+\sum_{I_0\in\mathcal I_\eta}
 t^{-w(I_0)}\prod_{e\in\mathcal T_\eta\setminus T_\sigma(I_0)} A_e^p .
\end{equation}
We claim that Theorem~\ref{thm:one} holds with
\begin{equation}\label{eq:pair}
 P_0=1+\prod_{\eta\in\mathcal D}Z_{\eta,0},\qquad
 P_1=1+t^{-p}\prod_{\eta\in\mathcal D}Z_{\eta,1}.
\end{equation}

\begin{proof}[Proof of Theorem~\ref{thm:one}]
Let $b_\eta=p\sum_{e\in\mathcal T_\eta}\ord_t A_e$. The term indexed by $I_0$ in \eqref{eq:Z} has order
\[ b_\eta-w(I_0)-p\sum_{e\in T_\sigma(I_0)}\ord_t A_e. \]
Each inactive row in $I_0$ adds at least $p$ through the last sum, offsetting its full weight. Removing these rows leaves an allowed independent set of weight at most $W_{\eta,\sigma}$. Thus every term has order at least $b_\eta-W_{\eta,\sigma}$, and the greedy set in Lemma~\ref{lem:greedy} attains this bound. The bound is nonpositive. The units in \eqref{eq:Z} and \eqref{eq:pair} therefore leave the orders unchanged. Subtracting cancels the common contributions $b_\eta$, so \eqref{eq:profit} gives
\[ \ord_t(P_0/P_1)=p-\sum_{\eta\in\mathcal D} (W_{\eta,0}-W_{\eta,1})=\widehat c_\lambda(a). \]

\emph{Compatibility.} Consider a sum $1+\sum_{\nu=1}^m L_\nu F^{v_\nu}$ with $v_\nu\ge0$ and all $F_i$ in the same cluster. Lemma~\ref{lem:column} first gives $1+L_1F^{v_1}$. At each subsequent step prescribe the column $v_\nu$ on the original sites and $-1$ at the preceding partial sum. The two terms of \eqref{eq:column} are then the preceding sum and the new summand. This realizes each $Z_{\eta,\sigma}$ by a cluster variable while keeping the comparison variables. The two final columns for \eqref{eq:pair} have zero entries on each other, so the last mutations commute. An unmutated column with entries $1,-1$ at the two resulting variables gives their quotient as an ordinary coefficient.

\emph{Original seed and size.} Substituting \eqref{eq:Sone} in \eqref{eq:compare} expresses the quotient using only initial monomials, $\Phi$ and positive operations. There are polynomially many contents and comparisons, and Lemma~\ref{lem:greedy} bounds the number of terms. The integers $\ell_j$ have $O(N\log(H+2))$ bits. Lemma~\ref{lem:size} now gives the claimed preparation time.
\end{proof}

\subhead{The compatible pair for the adjoint example}
Keep the highest weight and content fixed at $(1,1)$ and vary the string. We may omit the $D$ rows and all other contents. The string codes are $\ell(b^+)=12$ and $\ell(b^-)=4$. Write $A_{\pm,\sigma}=1+t^{\ell(b^\pm)-\sigma}S^{-1}$ and $\Psi_\sigma=(A_{+,\sigma}A_{-,\sigma})^3$. Here $S=S_1^9S_2^3S_3$ and hence
\[ S^{-1}=Y_1^{-9}Y_2^{-12}Y_3^{-4}(1+Y_1)^8 \]
by Section~\ref{sec:small}. The factor $(1+Y_1)^8$ is precisely the cluster monomial polynomial $\Phi$ of \eqref{eq:Sone}.

The three lines of the rank table give three terms, one for each possible greedy choice. In the first we take no $C$ row, in the second we take $C_+$, and in the third we take both. Multiplying the comparison factors for the unselected rows gives
\[ Z_\sigma=1+\Psi_{1-\sigma}\bigl(t^{-3}\Psi_\sigma+t^{-5}A_{-,\sigma}^3+t^{-6}\bigr),\qquad P_0=1+Z_0,\quad P_1=1+t^{-3}Z_1 . \]
For $a=b^+$ the orders of $(\Psi_0,\Psi_1)$ are $(-24,-30)$, and for $a=b^-$ they are $(0,-3)$. Thus
\[
\begin{array}{c|rr|r}
 a&\ord_t P_0&\ord_t P_1&\ord_t(P_0/P_1)\\ \hline
 (1,1,0)&-59&-60&1\\
 (0,1,1)&-9&-11&2
\end{array}
\]
The contribution $\ord_t(\Psi_0\Psi_1)$ cancels from the difference in each line. The direct formula of Section~\ref{sec:small} gives the same answer with just one flag mutation.

\begin{remark}\label{rem:scale}
For fixed nonzero content $\gamma$ we can dispense with the extra parameter $t$ in the substitutions at the cost of multiplying the order by $\delta=\gcd_i\gamma_i$. Indeed, choose integers $u_i$ with $\sum_i u_i\gamma_i=\delta$. For $\mathcal D=\{\gamma\}$ replace $t$ in \eqref{eq:compare}--\eqref{eq:pair} by the initial monomial $\prod_i\Gamma_i^{u_i}$ of order $\delta$ and use $\Lambda_i^{-\delta}$ and $S^{-\delta}$ for the two inverses in \eqref{eq:compare}. This gives $\delta\widehat c_\lambda(a)$, hence the degree itself for primitive content. If all initial orders are divisible by $\delta$, every positive expression in these coefficients has order divisible by $\delta$.
\end{remark}

\subsection{Marking a prescribed string}\label{sec:mark}

The preceding formula computes a degree by an order. To count strings with multiplicities we also need control of the leading coefficient. We use the strict comparisons of \eqref{eq:min} throughout the calculation.

To test an equality $v=0$ between integral orders we use $\min(1,|v|)$. It is zero when the equality holds and one otherwise. A product of the corresponding monic expressions has constant term one if every equality holds and zero otherwise.

\begin{proof}[Proof of Theorem~\ref{thm:marked}]
For each candidate $b$ of height at most $H$ we compute the order $\widehat c_\lambda(b)$ by \eqref{eq:compare}--\eqref{eq:pair}, using the fixed power $t^{-\ell(b)}$ in place of $S^{-1}$ and using the strict rule just described. Only $\lambda$ remains a variable in this calculation. Let $\eta(b)$ be the content of $b$. For $0\le d\le H$ form monic quantities $U_b,V_{b,d},W_b$ of respective orders
\[ \sum_i\min(1,|\eta(b)_i-\gamma_i|),\qquad \min(1,|\widehat c_\lambda(b)-d|),\qquad \sum_j\min(1,|b_j-a_j|). \]
Sum over candidates and degrees to obtain
\[ R=w\sum_{b:\,|b|\le H}\ \sum_{d=0}^H U_b V_{b,d} X^b q^d (1+zW_b). \]
A string of the required content contributes in order zero precisely in its first degree. The absence value $H+1$ contributes for no $d$. The term $zW_b$ contributes precisely when $b=a$. Lemma~\ref{lem:marked} gives $P^\sharp$. At fixed type the number of $b,d$ is polynomial in $H+1$. Theorem~\ref{thm:one} and Lemma~\ref{lem:size} prove the size assertion.
\end{proof}

There is a common simplification for Theorems~\ref{thm:two} and~\ref{thm:marked} when $h=H>0$. Substitute $\prod_i\Gamma_i$ for $t$ and use powers $Y_j^H$ for the formal flag letters inside the calculation. The product is taken in the original letters and has order $H$. The new orders are the old orders multiplied by $H$, so all lowest coefficients are unchanged. This requires no independent scale letter in the initial substitutions.

\subsection{The monomial added at a string}\label{sec:leadingrecord}

Suppose several strings first occur in degree $d$. We can distinguish them by keeping track of the individual root monomials of degree $d$ that appear in row reduction. For this purpose we use the polynomial coordinates of Section~\ref{sec:moment}, in which the filtration is ordinary total degree.

Fix a total order on the monomials of each content, giving precedence to greater total degree. Assume that, at fixed type, we can compare monomials of equal degree in polynomial time. For a subspace $W$ of the polynomial space write $\mathcal L(W)$ for the set of all greatest monomials of its nonzero vectors. Echelon reduction gives $|\mathcal L(W)|=\dim W$, and inclusion of subspaces gives inclusion of these sets.

Let $W_\sigma$ be the common kernel in content $\gamma$ of the active $D,C$ rows for cut $\sigma$. This is the kernel at $d=H$, when no $J$ rows occur. Thus $W_0\subseteq W_1$. When $a$ occurs, $W_0$ has codimension one in $W_1$ by Lemma~\ref{lem:diff}. Hence there is exactly one monomial
\[ X^{u(a)}\in\mathcal L(W_1)\setminus\mathcal L(W_0). \]
Among the leading monomials of vectors in $W_1\setminus W_0$ this is the smallest. Indeed, if a vector in this difference had a smaller leading monomial, we could cancel it using a vector in $W_0$. Continuing in decreasing order would reduce the vector to zero, contrary to its nonzero class modulo $W_0$. In particular $|u(a)|=c_\lambda(a)$, where $|u|=\sum_\beta u_\beta$. We let the dependence on $\lambda$ be implicit in $u(a)$.

\begin{theorem}\label{thm:grecord}
In the range of Theorem~\ref{thm:one}, take independent markers $z,q$ and $U_\beta$ for the positive roots $\beta$, and write $U^u=\prod_{\beta>0}U_\beta^{u_\beta}$. A quotient $R$ of two compatible principal polynomials has order zero and
\[
 \lc_t R=
 \begin{cases}
 zq^{c_\lambda(a)}U^{u(a)}&\text{if $a$ occurs},\\
 1&\text{otherwise}.
 \end{cases}
\]
For any one marker, substituting $t$ for it and one for all other markers gives an order equal to its exponent in this formula. The seed and substitutions have polynomial size at fixed type. With positive rational operations on the unextended flag, the same expression uses only initial monomials and the single cluster monomial polynomial $\Phi$ of \eqref{eq:Sone}.
\end{theorem}
\begin{proof}
\emph{Which rows to mark.} For each content $\eta\in\mathcal D$ order the rows as follows. Take all $D$ rows in a fixed order, then all $C_b$ in decreasing lexicographic order, then the coefficient rows of the individual monomials $X^u$ in decreasing order. Write $m$ for the number of rows in this list. Give row $\rho$ the weight $w_\rho=m+1-\rho$ for $1\le\rho\le m$. Attach $L_\rho=zq^{|u|}U^u$ to the monomial row for $X^u$ and $L_\rho=1$ to all other rows.

Use all active $D,C$ rows and all monomial rows as the allowed list. Select a basis greedily from this list. The selected monomial rows are precisely the greatest monomials on the common kernel of the active rows. In fact a coefficient row is accepted if and only if it is nonzero on some vector annihilated by all earlier allowed rows. The earlier monomial rows say exactly that all greater coefficients vanish.

\emph{Separating ties.} As in Lemma~\ref{lem:greedy}, form a list $\mathcal B$ of the possible greedy bases by varying the capped highest coordinates and taking every prefix of the $C$ rows. Remove duplicates. Write $A_{\rho,\sigma}$ for the comparison in \eqref{eq:compare} for an individual $D$ or $C$ row and use $A_{\rho,\sigma}=1$ for a monomial row. Set $p'=H+2$ and form
\[ Q_{\eta,\sigma}(z,q,U)= \sum_{J\in\mathcal B} t^{-p'\sum_{\rho\in J}w_\rho} \prod_{\rho\notin J} A_{\rho,\sigma}^{p'(m+1)} \prod_{\rho\in J} L_\rho . \]

The greedy basis is the unique minimizer of the order when all markers have order zero, and also when one marker has order one and the rest have order zero. To see this, subtract the common order $p'(m+1)\sum_\rho\ord_t A_{\rho,\sigma}$. Minimizing the remainder amounts to maximizing the sum of
\[ p' w_\rho-\ord_t L_\rho+p'(m+1)\ord_t A_{\rho,\sigma} \]
over the selected rows. An inactive row has strictly negative weight. The allowed weights are positive and strictly decreasing, since $0\le\ord_t L_\rho\le\max(1,H)<p'$. The monomial rows span the dual space, so an optimal basis cannot contain an inactive row. The greedy basis attains the maximal rank on every initial segment of the allowed list. Equality of weights forces these same counts at every segment since the successive weight differences are positive. This determines the basis. It is available in $\mathcal B$.

\emph{Cancellation.} Denote the specialization at all markers one by $Q_{\eta,\sigma}(1)$. Take
\[ R=\prod_{\eta\in\mathcal D}\frac{Q_{\eta,1}(z,q,U)Q_{\eta,0}(1)}{Q_{\eta,1}(1)Q_{\eta,0}(z,q,U)} . \]
Within each cut the leading coefficients of the comparison factors cancel, even when they exceed one. For $\eta\ne\gamma$ the cuts select the same basis. On the given content the ratio of the selected products of markers is exactly the marker of the additional monomial, or one if the kernels agree. The same minimizing bases under the single-marker substitutions prove the order assertion.

The number and construction cost of the bases satisfy the same polynomial bounds as in Lemma~\ref{lem:greedy}. All marker exponents and row weights have polynomial bit length. Substituting \eqref{eq:Sone} gives the assertion on the flag. Proposition~\ref{prop:program} and Lemma~\ref{lem:size} give the compatible quotient and the bound on the extension.
\end{proof}

In particular, any integral linear function of $u(a)$ is the order of a Laurent monomial in these specialized expressions. Appendix~\ref{sec:rowbounds} explains how to discard redundant comparisons.

\section{Counting graded multiplicities by standard monomials}\label{sec:series}

In Section~\ref{sec:rank} we imposed equations for all exponents above a prescribed string. If we want only $K_{\lambda,\mu}(q)$ we can forget this ordering altogether. It suffices to count basis elements of each degree in the associated graded space. We will do so for \emph{all} weights using one finite list of generators and one finite list of forbidden monomials. Neither list depends on $H$.

Proposition~\ref{prop:fg} proves finite generation. Proposition~\ref{prop:standard} gives the resulting counting formula, and Section~\ref{sec:generators} makes the two lists explicit in type $A_2$. Section~\ref{sec:digits} will turn the count into a single principal polynomial.

\subsection{Keeping the weight spaces separate}

The \emph{Cartan algebra} $\mathcal A=\CC[U^-\backslash G]$ is the direct sum of the $V(\lambda)$, with Cartan multiplication. On the open chart the product multiplies the polynomials $f_v$ and adds the highest weight degrees. Define
\[ \mathcal F_d\mathcal A=\bigoplus_{\lambda,\mu} F_d(\lambda,\mu), \qquad \mathcal R=\bigoplus_{d\ge0}(\mathcal F_d\mathcal A)\,\tau^d \subset \mathcal A[\tau]. \]
Here $\tau$ is an indeterminate. The Leibniz rule makes the filtration multiplicative, and $\mathcal R$ is its \emph{Rees algebra}.

 Taking the kernel of $E^{d+1}$ on all of $\mathcal A$ at once could allow cancellations between different original weights. The direct sum in this definition imposes the kernel condition in each weight separately.

\begin{prop}\label{prop:fg}
The Rees algebra $\mathcal R$ and the associated graded algebra
$\mathcal D_{\rm gr}=\mathcal R/\tau\mathcal R$ are finitely generated with their gradings by $\lambda,\gamma,d$.
\end{prop}
\begin{proof}
We first find a finitely generated algebra of functions on the cotangent bundle of $G/U$. We then restrict these functions to a regular fiber. Under this restriction the degree in the cotangent directions becomes the Brylinski--Kostant filtration on each weight space.

\emph{The invariant algebra.} Write $\mathfrak g,\mathfrak t,\mathfrak u$ for the Lie algebras of $G,T,U$, and let $B^+=TU$ have Lie algebra $\mathfrak b$. Fix an invariant nondegenerate form on $\mathfrak g$. We obtain the identification
$T^*(G/U)=G\times^U\mathfrak b$, where $(g,\xi)\sim(gu,\operatorname{Ad}_{u^{-1}}\xi)$ for $u\in U$. The right action of $t\in T$ sends $[g,\xi]$ to $[gt,\operatorname{Ad}_{t^{-1}}\xi]$. The ring $\mathcal O$ of regular functions on $T^*(G/U)$ is finitely generated by \cite[Lemma~3.6.2]{GR}.

The left $U^-$-invariants are also finitely generated. Evaluation at $1U^-$ identifies $(\mathcal O\otimes\CC[G/U^-])^G$ with $\mathcal O^{U^-}$ for the diagonal action. The inverse sends $f$ to the map $gU^-\mapsto g\cdot f$. Since Cartan multiplication generates $\CC[G/U^-]$ from the fundamental representations, finite generation follows from the theorem on reductive invariants \cite[Theorem~1.24(i)]{Brion}.

\emph{Restriction to a regular fiber.} Recall that $h_0=-\rho^\vee$. This element is regular, $[E,h_0]=E$, and $[E,[E,h_0]]=0$. Restrict functions along $g\mapsto[g,h_0]$. This restriction respects the left $G$-action and the right $T$-action. We use the comparison theorem of Ginzburg and Riche to identify the filtration induced by restriction. Let $V=V(\lambda)$. On the multiplicity space of the left $G$-module $V^*$ and right weight $\mu$, restriction factors as
\begin{equation}\label{eq:gr}
 (V\otimes S(\mathfrak g/\mathfrak u)\otimes\CC_{-\mu})^{B^+}
 \longrightarrow V_\mu\otimes S(\mathfrak t)
 \xrightarrow{\ \mathrm{ev}_{h_0}\ } V_\mu .
\end{equation}
Here $S$ is the symmetric algebra and $\CC_{-\mu}$ is the one-dimensional character. The first arrow restricts to the Cartan subalgebra. The convention for right translation is $f(g)\mapsto f(gg')$ for $g'\in G$, so $V$ is the factor carrying this action on matrix coefficients.

The image of polynomial degrees at most $d$ under \eqref{eq:gr} is $V_\mu\cap\ker E^{d+1}$. To see the normalization, use the graded restriction diagram of \cite[Theorem~2.3.1]{GR} for the representation $V$. A degree-one polynomial has cohomological degree two. With the shift in that diagram, polynomial degrees at most $d$ have image after specialization equal to the geometric filtration through $2d+\mu(2\rho^\vee)$. The latter is the Brylinski--Kostant filtration through $d$ by \cite[Proposition~2.6.3]{GR}.

To check the hypothesis of this comparison, take the covector $\varphi$ corresponding to $h_0$ under the invariant form. It is regular and satisfies $(\operatorname{ad}^* E)^2\varphi=0$ by the bracket computation above. For evaluation on the regular fiber see \cite[\S8.6]{GR}.

\emph{The Rees algebra.} Passing to the $U^-$-fixed line in each left factor $V^*$ leaves the filtration on the multiplicity space unchanged. Send each fiber-homogeneous invariant of degree $j$ to its restriction times $\tau^j$. The image, with $\tau$ adjoined, is exactly $\mathcal R$, since the coefficient of $\tau^d$ then allows every image of degree at most $d$. This proves finite generation, also for the quotient. Splitting generators into homogeneous parts gives the indicated gradings.
\end{proof}

\subsection{A computable finite presentation}

In a polynomial presentation of $\mathcal D_{\rm gr}$, the monomials outside the initial ideal of relations form a basis. We call these the \emph{standard monomials}. To recognize one, it suffices to check that its exponent vector does not dominate any of the finitely many minimal exponents of the initial ideal. Here we compare vectors coordinatewise.

\begin{prop}\label{prop:standard}
From the pinned root system we can compute a matrix $A^\circ\in\NN^{2r\times s}$, a row vector $d^\circ\in\NN^s$ and a finite set $J\subset\NN^s$ such that
\begin{equation}\label{eq:standard}
 K_{\lambda,\mu}(q)
   =\sum_{\substack{v\in\NN^s,\ A^\circ v=(\lambda,\gamma)\\
                         u\not\le v\ \text{for all }u\in J}}
       q^{d^\circ v}.
\end{equation}
The first $r$ entries of each column of $A^\circ$ have positive sum.
\end{prop}
\begin{proof}
Choose homogeneous generators of $\mathcal D_{\rm gr}$ in positive highest weight size $|\lambda|=\sum_i\lambda_i$. The component of size zero consists of constants. Record $(\lambda,\gamma)$ and $d$ for each generator in $A^\circ$ and $d^\circ$. In a polynomial presentation with one variable per generator take the initial monomial ideal of the relations for any fixed monomial order. Let $J$ be the exponents of its minimal monomial generators. The standard monomials form a basis in each multidegree \cite{CLO}. This gives \eqref{eq:standard}.

We still need to know when we have found all the generators. Our test will compare ordinary dimensions, which we know from the Weyl dimension formula. To compute the candidate generators we use Proposition~\ref{prop:moment}. Let $\mathbf u,\mathbf z$ be two sets of $r$ grading variables and let $p_{v,d}$ be the homogeneous part of degree $d$ of $p_v$. The map
\[ [v]\longmapsto \mathbf u^\lambda\mathbf z^\gamma p_{v,d}(X),\qquad v\in F_d(\lambda,\mu), \]
embeds $\mathcal D_{\rm gr}$ as a multigraded subalgebra of a polynomial ring. We may choose rational bases in this embedding by Lemma~\ref{lem:tests}, using a split rational pinning. Indeed, the linear equations for each graded piece are rational and extension of scalars preserves their ranks.

Enumerate $|\lambda|$ in increasing order and take bases in each graded piece modulo products of previously found generators. For fixed $\lambda$ there are finitely many contents to try, bounded coordinatewise by the simple root coefficients of $\lambda-w_0\lambda$, with $w_0$ the longest element. Also $0\le d\le h$. At each size we compute the ideal of relations among the proposed generators by Gr\"obner basis elimination in the polynomial embedding \cite[Chapter~3]{CLO}.

We compare the Hilbert series of this subalgebra, graded by highest weight size, with
\[ \sum_{\lambda\in\NN^r} x^{|\lambda|} \prod_{\beta^\vee>0} \frac{\langle\lambda+\rho,\beta^\vee\rangle}{\langle\rho,\beta^\vee\rangle}, \qquad \rho=\sum_i\omega_i. \]
The product is over positive coroots. By Weyl's dimension formula \cite[\S28.1]{LieNotes} this is the required series, since passing to the associated graded preserves total dimension at each $\lambda$. It is an effective rational function obtained by summing monomials in the $\lambda_i$ separately. Equality of the two series proves equality of the subalgebra with the full algebra by inclusion and finite dimensions. Proposition~\ref{prop:fg} ensures eventual equality. Once equality holds, the initial ideal of the relations gives $J$.
\end{proof}

\subsection{Seven generators in type \texorpdfstring{$A_2$}{A2}}\label{sec:generators}

Return to the coordinates $X,Y,Z$ and integers $L,R,P,Q,k$ of Section~\ref{sec:small}. The following polynomials on $U$ represent seven homogeneous classes in the associated graded Cartan algebra. The two weight columns use fundamental coordinates for $\lambda$ and simple root coordinates for $\gamma$.
\begin{center}
\begin{tabular}{@{}ccccc@{}}
\toprule
Class & Representative & $\lambda$ & $\gamma$ & Degree\\
\midrule
$A_0$ & $1$ & $(1,0)$ & $(0,0)$ & 0\\
$A_1$ & $X$ & $(1,0)$ & $(1,0)$ & 1\\
$A_2$ & $Z$ & $(1,0)$ & $(1,1)$ & 2\\
$B_0$ & $1$ & $(0,1)$ & $(0,0)$ & 0\\
$B_1$ & $Y$ & $(0,1)$ & $(0,1)$ & 1\\
$B_2$ & $XY-Z$ & $(0,1)$ & $(1,1)$ & 2\\
$C$ & $XY-2Z$ & $(1,1)$ & $(1,1)$ & 1\\
\bottomrule
\end{tabular}
\end{center}

\begin{prop}\label{prop:small}
The seven indicated classes generate the associated graded algebra in type $A_2$. The two forbidden products for a standard monomial basis are $A_0B_2$ and $A_2B_0$.
\end{prop}
\begin{proof}
Taking the top coefficients in the translation by $\exp(zE)$ gives $2A_0B_2=A_1B_1=2A_2B_0$. Both outer products can be reduced to the middle one, decreasing the total exponent on $A_0,A_2,B_0,B_2$.

Let the exponents on $A_i,B_i,C$ be $a_i,b_i,s$. Then $a_0-b_2=\lambda_1-\gamma_1$ and $b_0-a_2=\lambda_2-\gamma_2$. Avoiding the two products forces $b_2=R$, $a_2=L$ and fixes $a_0,b_0$. The remaining exponents are $a_1=P-s$ and $b_1=Q-s$. Thus $0\le s\le k$ and each such monomial is the class of $f_s$ of degree $h-s$ in the proof of Proposition~\ref{prop:A2}. The classes form a basis, proving the assertion. For example, for the lexicographic order with $A_0$ first and $A_2$ second, the two forbidden products minimally generate the initial ideal.
\end{proof}

For the adjoint zero weight space the standard monomials are $C$ and $A_1B_1$. Their degrees are one and two. The equality $2A_0B_2=2A_2B_0$ in degree two is exactly the cancellation in the introduction. The difference of their representatives, $XY-2Z$, survives in degree one as the generator $C$.

For each class the pair $(\lambda,\gamma)$ gives a column of $A^\circ$. The last column of the table gives $d^\circ$, and the two forbidden products give $J$. These are all the data needed for Theorem~\ref{thm:two}.

\section{Logarithmic formulas for graded sums}\label{sec:digits}

In the adjoint example we counted the two standard monomials by inspection. How can we count standard monomials by degree for arbitrary highest weights using only logarithmically many mutations?

Proposition~\ref{prop:standard} reduces the count in every type to a fixed system of linear equations and divisibility tests on monomials. We will read their exponents one binary digit at a time. The crucial point for the cluster formula is that we can add the contributions of all partial choices with the same possible continuations. For the graded multiplicity a fixed number of sums per digit suffices. To prescribe the first degrees in Theorem~\ref{thm:assignment} we will need more sums near the end of the calculation.

\subsection{Selecting a binary digit}

Number the digits from the right, starting at $j=0$. We seek a positive expression whose constant term is one if the proposed digit at place $j$ is correct and zero otherwise. We can do this using only the strict comparisons of Section~\ref{sec:exchange}.

\begin{lemma}\label{lem:bits}
Let $R$ be monic at lowest order, with $\ord_t R=n$ and $0\le n<2^l$. With $O(l)$ strict additions we can construct \emph{digit selectors} $S_{j,0},S_{j,1}$ for $0\le j<l$. If the $j$th digit of $n$ is $b$, then $S_{j,b}$ has lowest term one and $S_{j,1-b}$ has positive order. We can also realize each digit as the order of an expression monic at lowest order.
\end{lemma}
\begin{proof}
For $l=0$ there is nothing to do. Otherwise start with $R_{l-1}=R$ and read downwards from $j=l-1$ to $0$. At place $j$ the order of $R_j$ is the remainder $n_j$ after the higher digits have been removed. To decide whether $n_j\ge2^j$, compare $n_j$ with the half-integer $2^j-\tfrac12$. Scaling the difference by four keeps the orders integral and separates them from both zero and one. Set
\begin{equation}\label{eq:digit}
 Z_j=t^{2-4\cdot 2^j}R_j^4,\qquad
 S_{j,0}=\frac{Z_j}{1+Z_j},\quad S_{j,1}=\frac1{1+Z_j},\quad
 D_j=\frac{t+Z_j}{1+Z_j}.
\end{equation}
For digit zero, $\ord_t Z_j\le-2$ and the lowest terms of $S_{j,0}$ and $D_j$ are both one. For digit one, $\ord_t Z_j\ge2$ and the lowest terms of $S_{j,1}$ and $D_j$ are $1$ and $t$, respectively. The other selector has positive order in each case. Thus $R_{j-1}=R_j/D_j^{2^j}$ has the required order for the next step.
\end{proof}

\subsection{One path sum and two cluster formulas}\label{sec:graph}

A \emph{Presburger formula} uses integer addition, order, integer constants, congruences of fixed moduli, Boolean operations and quantification over integers. Multiplication by a fixed integer is allowed. The conditions in \eqref{eq:standard} are of this form. For instance, excluding divisibility by $A_0B_2$ means requiring that at least one of the two exponents be zero.

We read a tuple of nonnegative integers in parallel, one column of bits at a time, starting at the units digit. We allow any number of leading zeros. A \emph{deterministic synchronous automaton} has finitely many states, an initial state, a set of accepting states and one transition out of each state for each column of bits. It accepts a tuple if it reaches an accepting state after reading the last column. For example, to check $x_1+x_2=x_3$ we need only remember the carry and whether a digit has failed the equality.

\begin{lemma}\label{lem:auto}
A fixed Presburger relation on nonnegative integers is recognized by an effectively constructible deterministic synchronous automaton. For a relation on $(x,y)$ with finite fibers over $x$, if each $x_i$ fits in $l$ binary digits then each $y_i$ fits in $l+O(1)$ digits.
\end{lemma}

\begin{proof}
Following \cite{WB}, test $b+\sum_i a_ix_i=0$ with initial carry $c=b$. On reading a column $\delta$, reject if $c+\sum_i a_i\delta_i$ is odd and otherwise take half this sum as the new carry. Substituting $x_i=\delta_i+2x'_i$ gives the same equation with the new constant. The carries have absolute value at most $|b|+\sum_i |a_i|$. Accept if the final carry is zero.

Use a nonnegative slack variable for inequalities and track the residue and the current power of two for congruences. Product automata and complementation implement Boolean operations. For an existential quantifier allow all choices of the quantified digits, representing a signed integer by a difference of nonnegative integers. To allow longer witnesses, also accept states from which an accepting state can be reached with zeros in the free coordinates. Tracking sets of possible states restores determinism.

Finally, a state repeated after the first $l$ columns and before the last nonzero digit of $y$ would let us repeat the intervening segment arbitrarily often. This would preserve $x$ and acceptance while moving that last digit, contrary to finiteness of the fiber. Thus the excess length is bounded by the number of states plus one.
\end{proof}

We use the automaton to sum over labels $b$ and their degrees $d$ at fixed parameters $x$. A distinguished label $a$ lets us read one degree or mark one summand.

\begin{theorem}\label{thm:graph}
Let $\mathcal G\subset\NN^{m+n+1}$ be a fixed Presburger relation on $(x,b,d)$ with at most one $d$ for each $(x,b)$. Suppose $x\in\{0,\ldots,H\}^m$ and $a\in\{0,\ldots,H\}^n$ are obtained from flag orders by fixed integral calculations using sums, differences and minima. On extensions of the flag seed the following constructions use $O(\log(H+2))$ mutations and added vertices.
\begin{enumerate}[label=\textup{(\roman*)}]
\item If $(x,a,d)\in\mathcal G$, an ordinary coefficient and a quotient of two compatible principal polynomials each have order $d$.
\item For markers $X=(X_1,\ldots,X_n)$, $q,w,z$, one principal polynomial has lowest coefficient
\[ 1+w\sum_{\substack{(x,b,d)\in\mathcal G\\0\le b_i\le H}} X^b q^d(1+z\ind_{\{b=a\}}). \]
\end{enumerate}
After a fixed computation depending on $\mathcal G$, the bit cost of preparing the formulas is polynomial in $\log(H+2)$.
\end{theorem}

\begin{proof}
Include the bound as one more coordinate and use the fixed relation
\[ (x,b,d)\in\mathcal G,\qquad b_i\le H\quad(1\le i\le n). \]
Its fibers over $(x,H)$ are finite. Lemma~\ref{lem:auto} gives a common length $L=\lceil\log_2(H+1)\rceil+O(1)$ for all the coordinates, including $d$. We pad every tuple to exactly this length.

At place $j$ denote the possible digits of $(x,H),b,d$ by $\delta,\beta,\varepsilon$, respectively. Use \eqref{eq:min} to realize the known coordinates of $(x,H)$ and $a$ by expressions monic at lowest order. For $(x,H)$ multiply the selectors for the proposed bits $\delta$ and call the product $U_j(\delta)$. Write $V_j(\beta)$ for the analogous product for $a$ at the proposed bits $\beta$. By Lemma~\ref{lem:bits}, each product has lowest term one for a match and positive order for a mismatch.

Give each transition a weight. To sum the products of the weights along all accepting paths of length $L$, start with one at the initial state. At each place multiply the sum at each state by the weight of each outgoing transition and add the contributions arriving at the same state. Omit empty sums. Finally add the sums at the accepting states. Each accepted tuple contributes exactly once by determinism and the common length. If there is no accepting path of this length, (i) is vacuous and the initial principal polynomial one gives (ii).

For (i) give a transition at place $j$ the weight
\[ t^{2^j\varepsilon}\bigl(U_j(\delta)V_j(\beta)\bigr)^{2^L}. \]
Every path with even one mismatch has order at least $2^L$. An accepting path with the prescribed parameters and label has order $d<2^L$, since its degree fits in $L$ digits. Hence the path sum has order $d$ whenever $(x,a,d)\in\mathcal G$. Proposition~\ref{prop:program} realizes the path sum as an ordinary coefficient. Since we need its order only when $(x,a,d)\in\mathcal G$, we may use \eqref{eq:bound} with $C=2^L-1$ to obtain the compatible pair in (i).

For (ii) keep the degree as a power of $q$. Form the two path sums $R$ and $R_a$ with respective transition weights
\[ U_j(\delta)X^{2^j\beta}q^{2^j\varepsilon},\qquad U_j(\delta)V_j(\beta)X^{2^j\beta}q^{2^j\varepsilon}. \]
Only the paths matching $(x,H)$ contribute to $[t^0]R$. In $[t^0]R_a$ we must also have $b=a$. Every matching path contributes $X^bq^d$. All divisions take place before the markers enter, and the additions used to form the selectors are strict. Lemma~\ref{lem:marked} applied to $w(R+zR_a)$ gives (ii).

The same fixed automaton serves for all $H$. Thus each digit requires only a bounded number of additions, each realized by ordinary exchange. The powers used have $O(L)$ bits, so Lemma~\ref{lem:size} gives the preparation bound.
\end{proof}

The same argument works with any fixed linear bound on the labels in place of $H$. In (i) we can also compute several uniquely determined integers and take any fixed integral linear combination of their orders.

\subsection{The graded dimension and its optimal length}\label{sec:graded}

\begin{proof}[Proof of Theorem~\ref{thm:two}]
By Lemma~\ref{lem:tests} we may replace $\lambda$ by the capped weight $\lambda'$ with $\lambda'_i=\min(\lambda_i,\gamma_i)$. Thus all entries of $p^\circ=(\lambda',\gamma)$ are at most $H$, even for arbitrarily large $\lambda$. The expressions $\mathcal M(\Lambda_i,\Gamma_i)$ and $\Gamma_i$ of \eqref{eq:min}, \eqref{eq:S} and \eqref{eq:G} give these entries as orders.

Take $x=p^\circ$, $b=v$ and $d=d^\circ v$ in Theorem~\ref{thm:graph}, with the constraints of \eqref{eq:standard}. Every generator has positive highest weight size, so $\sum_i v_i\le|\lambda'|\le H$. In part (ii) use just the first path sum and set all $X_i=1$. Its constant term is $K_{\lambda,\mu}(q)$ by Proposition~\ref{prop:standard}. Thus the lowest coefficient of the resulting principal polynomial is $1+wK_{\lambda,\mu}(q)$, including when the weight is absent.

To see why logarithmic length is necessary, fix a color $i$ and let $\lambda=2m\omega_i$, $\lambda-\mu=m\alpha_i$ for $0\le m\le H$. The weight space is spanned by $f_i^m$ applied to a highest vector. Its filtration degree is $m$, so the required lowest coefficient $1+wq^m$ takes $H+1$ distinct values.

Choose the candidate with $m$ units at the first occurrence of $i$ and zeros elsewhere. The inverse in Proposition~\ref{prop:sweep} is homogeneous on this ray. Since the monomial substitutions for a given $H$ are fixed, the initial orders are affine in $m$ and the lowest coefficients are constant. Regard $m$ as real for comparing orders. On any interval where these two properties hold, a mutation compares two affine functions. They either agree throughout or have at most one point of equality. On each open subinterval of constant comparison the new order is affine and the new lowest coefficient constant, by the exchange relation and positivity. The same holds for a tie throughout an interval.

After $k$ mutations there are at most $2^k$ open intervals and $2^k+1$ boundary points. Thus $H+1\le 2^{k+1}+1$, which gives the lower bound.
\end{proof}

\subhead{A direct calculation with standard monomials}
For Theorem~\ref{thm:two} we can describe the states explicitly. A state records the carry $c$ in the equality $A^\circ v=p^\circ$ and a set $J'$ of minimal forbidden exponents for the unread part of $v$. Start with $(c,J')=(0,J)$ and read $l=\lceil\log_2(H+1)\rceil$ places from the units digit upwards. Given a choice $\beta\in\{0,1\}^s$ of the current digits of $v$, compute the required digits $\delta$ of $p^\circ$ and the new carry $c'$ by
\begin{equation}\label{eq:carry}
 c+A^\circ\beta=\delta+2c',\qquad \delta\in\{0,1\}^{2r}.
\end{equation}
Write the unread exponent before this step as $\beta+2v'$. For $u\in J'$ we have
\[ u\le\beta+2v'\quad\Longleftrightarrow\quad \lceil(u-\beta)/2\rceil\le v', \]
with coordinatewise rounding. Replace every $u$ by the vector on the right and keep only the minimal vectors. If zero occurs, discard the transition, since every continuation is then forbidden. The carry entries are bounded by the row sums of $A^\circ$, and no forbidden exponent can grow in any coordinate. This gives a finite set of states independent of $H$.

Let $S_{i,j,b}$ denote the selector \eqref{eq:digit} for digit $b$ at place $j$ of the $i$th entry of $p^\circ$. Give the transition \eqref{eq:carry} the weight
\begin{equation}\label{eq:trans}
 q^{\,2^j d^\circ\beta}\prod_{i=1}^{2r} S_{i,j,\delta_i}.
\end{equation}
Sum over the paths ending with carry zero. A path has order zero precisely when the required digits all agree with $p^\circ$, hence precisely when $A^\circ v=p^\circ$. At the end the unread exponent is zero, so the tests on $J'$ enforce standardness. By \eqref{eq:trans} each such path contributes $q^{d^\circ v}$. For $H=0$ the empty path contributes one.

\subhead{A carry in type $A_2$}
Double the highest weight in the opening example of this section and keep $\mu=0$. Now $\lambda=\gamma=(2,2)$ in their respective coordinates. The three standard monomials of Proposition~\ref{prop:small} are
\[ C^2,\qquad CA_1B_1,\qquad (A_1B_1)^2 . \]
The first and third have zero units digits in every exponent. For the middle monomial the units digits select $C,A_1,B_1$. Their columns in $A^\circ$ sum to $(2,2,2,2)$, so \eqref{eq:carry} gives four zero digits and carry $(1,1,1,1)$. At the next place this carry supplies exactly the four required ones. The middle path contributes $q^3$ at the units place, whereas the other two contribute $q^2$ and $q^4$ at the next place. The resulting lowest coefficient is $1+w(q^2+q^3+q^4)$.

\subsection{Matching strings with standard monomials}\label{sec:assignment}

Write $x=(\nu,\gamma)$, where $\nu_i=\min(\lambda_i,\gamma_i)$. Capping preserves every first degree by Lemma~\ref{lem:tests}. For Theorem~\ref{thm:assignment} we first construct a charge assignment at all weights and then modify it near the top of the filtration.

\begin{lemma}\label{lem:matching}
There is a computable charge assignment $d_0(x,b)$ with a Presburger graph. Suppose we are given a Presburger formula for the first degrees on a subfamily of strings, with at most one such string at each $(x,d)$. Then we can require $d_0(x,b)=c_\nu(b)$ on this subfamily.
\end{lemma}
\begin{proof}
The strings $b$ of content $\gamma$ with $(\nu,b)\in\mathcal S$ and the standard exponents $v$ in \eqref{eq:standard} with $A^\circ v=x$ form two Presburger families with finite fibers. Their cardinalities agree by Lemma~\ref{lem:strings} and Proposition~\ref{prop:standard} at $q=1$. Match each prescribed string of degree $d$ with the lexicographically least standard exponent at $x$ with $d^\circ v=d$. The graded dimension formula guarantees existence and the uniqueness hypothesis makes this a Presburger injection.

The complements have equal cardinalities over each $x$. Cluckers and Halupczok \cite[Theorem~5.2.2, \textup{(2)}$\Rightarrow$\textup{(5)}]{CH} give a Presburger family of bijections between them. Give each string the degree of its partner. We can find the bijection by enumerating formulas and testing the required properties by Lemma~\ref{lem:auto}. Presburger quantifier elimination \cite[\S1.1]{CH} gives a quantifier-free formula for the graph of $d_0$. Neither computation depends on $K$ or $H$.
\end{proof}

If the whole graph of first degrees is Presburger, we may instead match separately at each $(x,d)$, with arbitrary multiplicities. For example, in type $A_2$ with word $121$, match the string with last entry $L+j$ in Proposition~\ref{prop:A2} to the standard monomial with exponent $s=k-j$ on $C$ in Proposition~\ref{prop:small}. Its degree is $h-s=h-k+j$, exactly the first degree of that string. For $\lambda=\gamma=(2,2)$ the strings with last entries $0,1,2$ receive degrees $2,3,4$, respectively.

\subhead{Why the cap matters}
If we also bound $\lambda_i\le H$, we can use $\lambda$ itself in the graph. For unbounded $\lambda$ this change can invalidate the conclusion. In type $A_2$ with word $121$ take $\gamma=(1,1)$ and $\lambda=m\omega_1+\omega_2$ for $m\ge1$. By \eqref{eq:A2} the two strings $(1,1,0)$ and $(0,1,1)$ have first degrees one and two. Interchange these degrees for odd $m$ and keep the first degrees in all other cases. The new assignment is Presburger definable in the full weight and preserves the distribution. Yet at height two its value on $(1,1,0)$ alternates indefinitely. The initial flag orders on this ray are eventually affine in $m$ by Proposition~\ref{prop:sweep}, and sums, differences and minima preserve this property. Hence no fixed positive formula can recover this assignment by its order.

\subsection{The highest degrees of the filtration}

For an occurring pair $s=(\lambda,a)\in\mathcal S$ let $\delta(s)=|a|-c_\lambda(a)$. This difference measures how much the filtration degree can decrease when we add vectors of smaller leading string to the theta vector of string $a$. For $k\ge0$ write
\[ \mathcal S_k=\{s\in\mathcal S:\delta(s)\ge k\}. \]
In particular $\mathcal S_0=\mathcal S$. By Proposition~\ref{prop:top}, $\mathcal S_0\setminus \mathcal S_1$ consists of the least strings in their respective weight spaces.

\begin{prop}\label{prop:layers}
For fixed type and word, $\mathcal S_k$ is a union of finitely many translates $b+\mathcal S$. We can compute a list of such $b$ in time polynomial in $k+1$. For $K\ge1$ a positive expression in the original flag coefficients and $t$, of size polynomial in $K$, has order $\min(K,\delta(s))$ on all occurring pairs, without a height bound.
\end{prop}

\begin{proof}
Both the leading exponent and the filtration degree add on Cartan products of nonzero weight vectors by Lemma~\ref{lem:strings} and Proposition~\ref{prop:moment}. Indeed, the word polynomials multiply, as do the highest homogeneous parts in the coordinates $\kappa$. Multiplying representatives of least degree gives
\[ c_{\lambda+\nu}(a+b)\le c_\lambda(a)+c_\nu(b). \]
Thus $\mathcal S_k+\mathcal S\subseteq\mathcal S_k$. We bound the size of a generating set for this ideal and the coordinates of its elements.

\subhead{A bound on the translates}
For $k>0$ consider the ideal
\[ I_k=\bigoplus_{\lambda,\mu} F_{h-k}(\lambda,\mu)\subseteq\mathcal A,\qquad h=\operatorname{ht}(\lambda-\mu) \]
where the sum runs over occurring weights. Lift the fixed homogeneous generators of $\mathcal D_{\rm gr}$ in Proposition~\ref{prop:standard} to weight vectors $f_i$ of heights $h_i$ and filtration degrees $d_i$. Each $F_d$ is spanned by products of the appropriate weight and highest weight degree with $\sum_i d_i n_i\le d$, where $n_i$ are the exponents. Indeed, express the class in degree $d$ as a sum of products, subtract their lifts and descend in degree. Thus $I_k$ is generated by products satisfying $\sum_i(h_i-d_i)n_i\ge k$. In a coordinatewise minimal solution every factor contributes at least one. Since any $k$ such factors suffice, $\sum_i n_i\le k$.

Choose a Hilbert basis of $\mathcal S$ and take a polynomial ring $R$ with one variable per generator. Send the variables to weight vectors with those leading pairs. Products realize every pair, so triangular reduction in each weight space gives a surjection $\pi:R\to\mathcal A$. All these choices are effective. We can compute a Hilbert basis from the inequalities for $\mathcal S$, choose representatives by the coefficient tests of Section~\ref{sec:rows}, and compute the fixed kernel by elimination using $\mathbf u^\lambda\mathbf z^\gamma p_v$ as in Proposition~\ref{prop:standard}. Choose fixed polynomial representatives of the $f_i$. It follows that $\pi^{-1}I_k$ has generators of total degree $O(k+1)$.

Order monomials lexicographically by $(|\lambda|,\lambda,a)$ for their leading pairs $(\lambda,a)$, breaking ties by any monomial order. This is a term order since pairs add and every variable has positive highest weight size. For each $s\in\mathcal S$ let $m_s$ be the least monomial with pair $s$. Every divisor of $m_s$ is least for its own pair, since replacing that divisor by a smaller representative would decrease $m_s$.

For $s\in\mathcal S_k$ take a vector in $I_k$ with leading pair $s$ and expand it in the basis $\{\pi(m_{s'})\}$ of its weight space. Triangularity gives a polynomial in $\pi^{-1}I_k$ with leading monomial $m_s$. The recursive degree bound of Dub\'e \cite{Dube}, in the form of \cite[Corollary~2 and \textup{(5)--(7)}]{Mal}, gives a Gr\"obner basis of $\pi^{-1}I_k$ of degrees polynomial in $k+1$. Indeed, the number of variables is fixed, so the recursion uses a fixed number of additions and binomial polynomials of fixed orders, starting from a generator degree bound of $O(k+1)$.

Some leading monomial of this basis divides $m_s$. If its pair is $b$, the divisor property identifies it with $m_b$. In the corresponding basis polynomial no other term can have pair $b$, by minimality. After applying $\pi$ and projecting to the highest weight degree and content of $b$, every other surviving term has strictly smaller string. The projection lies in $I_k$, so $b\in\mathcal S_k$. The quotient monomial has pair $s-b$, as required.

The degree bound gives a polynomial bound on the highest weight size of $b=(\nu,a')$, hence also on $|a'|\le\operatorname{ht}(\nu-w_0\nu)$. We can therefore enumerate all pairs up to these bounds and keep those in $\mathcal S_k$ by the rank test of Section~\ref{sec:rank}. At fixed type and word there are polynomially many pairs. The bit estimates in Appendix~\ref{sec:rowbounds} give polynomial time. We use the degree bound only to stop the enumeration.

\subhead{Reading the difference on the flag seed}
Write $\mathcal S=\{s\in\ZZ^{r+N}:L_i(s)\ge0\ \text{for all }i\}$ with fixed integral linear forms $L_i$. The indicator of $b+\mathcal S$ on the lattice is
\[ \max\bigl(0,\min(1,\min_i(1+L_i(s)-L_i(b)))\bigr). \]
Take the maximum over the list for $\mathcal S_k$, using zero for an empty list. Summing the resulting indicators for $1\le k\le K$ gives $\min(K,\delta(s))$. Proposition~\ref{prop:tel} gives the coordinates of $s$ as orders. Addition, inversion and multiplication of positive expressions realize minimum, negation and addition of orders, and powers of $t$ supply the constants.
\end{proof}

\subhead{One translate in type $A_2$}
For $121$ let $s_*=(\omega_1+\omega_2,(1,1,0))$. Then $\mathcal S_k=ks_*+\mathcal S$. Indeed, by Proposition~\ref{prop:A2} occurrence means $L\le a_3\le\min(\gamma_1,\gamma_2)-R$, and $\delta$ is the distance from $a_3$ to the upper bound. Subtracting $ks_*$ leaves $L,R,a_3$ unchanged and decreases the upper bound by $k$. If $\delta\ge k$, both $\lambda_i$ and both $\gamma_i$ are at least $k$, as is $a_1=\gamma_1-a_3$. Thus the subtraction gives an occurring pair exactly when $\delta\ge k$.

\subsection{Listing small fibers of linear inequalities and congruences}

To prescribe degrees we will change the assignment of Section~\ref{sec:assignment} on a small set in each weight space. The next lemma controls the cost of listing this set independently of the highest weight.

\begin{lemma}\label{lem:smallfibers}
Let $x,y$ be integer tuples of fixed lengths. Suppose a relation on $(x,y)$ is given by Boolean combinations of tests
\[ L(x,y)\le c,\qquad L(x,y)\equiv c\pmod q, \]
where the integral linear forms and positive moduli belong to fixed finite lists. Suppose the formula length and the absolute values of the constants are polynomially bounded in $K$. Let $B\ge1$ be a given polynomial bound in $K$ for the cardinality of every fiber over $x$. In time polynomial in $K$ we can partition the parameter space by tests of the same kind and list each fiber in lexicographic order by rational affine functions of $x$. The new forms, moduli, slopes and denominators belong to finite lists independent of $K$. All new constants are polynomially bounded in absolute value.
\end{lemma}

\begin{proof}
Let $m$ be the number of coordinates of $y$. For $m=0$ split the parameter space according to the given formula. Take $B$ integral and let $q_0$ be a common multiple of the moduli. For each subset of the fixed forms whose $y$-parts have rank less than $m$, choose a nonzero integer vector $v$ in their common $y$-kernel with entries divisible by $q_0$. Fix $C\ge1$ bounding $|L(0,v)|$ for all these vectors and all forms.

At any solution consider all inequality tests with $|L(x,y)-c|\le CB$, including tests that are false there. Their $y$-parts have rank $m$. Otherwise the corresponding $v$ would preserve these values at $y+jv$ for $0\le j\le B$. Every other inequality would keep its truth value, since its left side changes by at most $CB$. The congruences would also be unchanged. The entire Boolean formula would therefore hold at $B+1$ distinct points.

If there are $R$ inequality tests, we obtain at most $\binom Rm(2CB+1)^m$ candidates by choosing $m$ independent tests and solving $L(x,y)=c+e$ with $|e|\le CB$ integral in each. The coefficient matrices come from a fixed finite list. In particular the denominators are bounded independently of $K$.

Test integrality, substitute in the relation and compare every two candidates lexicographically. Clearing denominators gives a fixed list of, say, $s$ forms and a fixed common modulus $Q$. For each form split its values into intervals and singletons at the thresholds and record the residue modulo $Q$. With $p$ thresholds in all there are at most $[Q(2p+1)]^s$ joint cases. Within each case the tests suffice to delete invalid candidates and repetitions and to sort the rest. Inconsistent comparisons can occur only on empty cases, which we may discard. Both the number of candidates and $p$ are polynomially bounded in $K$.
\end{proof}

\subsection{The first strings in lexicographic order}\label{sec:firststrings}

Write $h(s)=|a|$ for $s=(\lambda,a)$ and compare pairs in the same weight space by their strings. We first show that the position of a string bounds its distance from the top degree.

\begin{prop}\label{prop:firststrings}
There is a computable integer $C_0\ge1$, depending only on the type and word, such that the $j$th string $a$ in increasing order satisfies
\[ h-c_\lambda(a)\le C_0(j-1). \]
\end{prop}
\begin{proof}
Write $s=(\lambda,a)$. Consider the monoid of pairs $(u,v)\in\mathcal S^2$ of the same highest weight and content, with no order imposed. It has a finite Hilbert basis since it is cut out by homogeneous linear equations in $\mathcal S^2$. For each $s'$ in the same weight space with $s'\le s$, decompose $(s,s')$ in this basis. A generator $(u,v)$ with $u\ne v$ can occur at most $j-1$ times. Indeed, if $u>v$, replace successive copies of $u$ by $v$ in $s$. If $v>u$, replace copies of $v$ by $u$ in $s'$. In either case all the resulting strings are distinct and at most $a$.

For the defining forms $L_i$ of $\mathcal S$ in Proposition~\ref{prop:layers} it follows that $|L_i(s)-L_i(s')|\le B=C_1(j-1)$, where $C_1$ bounds the sums of $|L_i(u)-L_i(v)|$ over the Hilbert basis. Take $C_1$ integral. In a Hilbert basis $(w_l)$ of $\mathcal S$ write
\[ s=\sum_l n_l w_l,\qquad r=\sum_l\min(n_l,B)w_l,\qquad t=s-r. \]
Since the $L_i(w_l)$ are nonnegative integers, $L_i(r)\ge\min\{B,L_i(s)\}$. Thus $L_i(t)\le L_i(s')$ for every $i$, and $s'-t\in\mathcal S$.

Translation by $t$ now identifies the strings up to $r$ in its weight space with those up to $s$ in the original space. Multiplication by the theta vector of pair $t$ gives an isomorphism of the corresponding spans. Indeed, it shifts each leading pair by $t$, so the images have exactly the required leading pairs. It increases each filtration degree by $h(t)$ by Propositions~\ref{prop:moment} and~\ref{prop:top}. Hence $\delta(s)=\delta(r)\le h(r)\le B\sum_l h(w_l)$.
\end{proof}

For some weights, the strings at the beginning of the order admit a single formula even when their number grows linearly with the height. Let $P$ be the real polytope obtained by fixing the highest weight and content in the string cone with the inequalities \eqref{eq:highcuts}. Starting with $P$, minimize the first coordinate, then the second on the minimizing face, and continue. Call a one-dimensional face in this sequence an \emph{initial edge}, allowing $P$ itself. The sequence can pass directly to a vertex, in which case there is no such edge.

\begin{theorem}\label{thm:segment}
Suppose an initial edge contains the strings $a_0<\cdots<a_{m-1}$, with $m\ge2$. Then
\[ c_\lambda(a_j)=h-ej\qquad(0\le j<m), \]
where $e$ is a positive integer bounded in terms of the type and word. The graph on all such edges is Presburger in $(\nu,\gamma,a_j,d)$. In particular, if $\dim P\le1$, the formulas of Theorem~\ref{thm:graph} recover the actual first degrees and the full marked sum in $O(\log(H+2))$ mutations and added vertices.
\end{theorem}

\begin{proof}
Let $F$ be the edge, $P_0$ its lexicographically first endpoint and $v$ its primitive integral direction pointing towards the other endpoint. Choose $D\ge1$ clearing both endpoints. The strings on $DF$ are $DP_0+iv$ for $0\le i\le L$, say. For each $n\ge1$ let $W_n$ be the span of the theta vectors on $nF$ in $V(n\lambda)_{n\mu}$. These strings form an initial interval of the full order, since each minimization commutes with dilation. Thus $W_n$ consists of zero and the vectors with leading string on $nF$. Additivity of leading strings gives $W_nW_{n'}\subseteq W_{n+n'}$.

\subhead{A polynomial coordinate on the edge}
Write $f_0,\ldots,f_L$ for the theta vectors of $W_D$ in order and set $z=f_1/f_0$ in the fraction field of the Cartan algebra. For $1\le k\le L$, the products $f_i f_0^{k-1}$, $0\le i\le k$, realize the first $k+1$ strings of $W_{kD}$. The string of $f_1^k$ is the last of these. Expanding in this span and dividing by $f_0^k$ shows inductively that $f_k/f_0$ is a polynomial of degree $k$ in $z$. The powers of $z$ are independent by their distinct leading exponents after clearing denominators. Hence $W_D/f_0=\CC[z]_{\le L}$.

Let $g$ be the first theta vector of $W_1$. Write $Da_0=DP_0+pv$. Then $0\le p<D$, since otherwise $a_0-v$ would be an earlier lattice point of $F$. Thus $g^D/f_0$ has degree $p$ in $z$. For $0\ne u\in W_1$ of string $a_j=a_0+jv$ we have
\[ \frac ug=\frac{ug^{D-1}/f_0}{g^D/f_0}\in\CC(z),\qquad \left(\frac ug\right)^D\frac{g^D}{f_0}=\frac{u^D}{f_0}\in\CC[z]. \]
The $D$th power of the reduced denominator divides a polynomial of degree $p<D$, so $u/g$ is a polynomial. The right side has degree $p+Dj$ by its string. Hence $\deg_z(u/g)=j$ and $W_1/g=\CC[z]_{\le m-1}$.

\subhead{The two orders}
Use the coordinates $\kappa$ of Proposition~\ref{prop:moment} and extend total degree to fractions by subtraction. By Proposition~\ref{prop:top}, $p_{f_0}$ and $p_{f_1}$ both have degree $Dh$. Their highest parts are proportional, since the only monomial of that degree and content uses simple roots alone. For the ratio $\alpha$ of the highest part of $p_{f_1}$ to that of $p_{f_0}$ we have $\deg(z-\alpha)=-e<0$. The vectors $g(z-\alpha)^j$ therefore have strings $a_j$ and distinct degrees $h-ej$. They are a basis of $W_1$. Adding vectors of earlier string cannot lower these degrees, and no string outside the edge precedes them. This proves the formula.

\subhead{Uniformity}
In $W_D$ the vector $f_1-\alpha f_0$ realizes the first degree of the second string, since $f_0$ has degree $Dh$. Hence $e=Dh-c_{D\lambda}(DP_0+v)$, so $e\le C_0$ by Proposition~\ref{prop:firststrings}. Proposition~\ref{prop:layers} therefore determines $e$ by fixed linear tests. Capping $\lambda$ preserves $P$, since Lemma~\ref{lem:tests} preserves its lattice points after every integral dilation. We may use a fixed $D$ throughout, the least common multiple of the absolute values of the nonzero maximal minors of the constraint matrix. Testing the finitely many possible vertex formulas and comparing their coordinates determines the minimizing faces by rational linear tests. Edge directions belong to a finite list, since the active normals do. For each fixed choice of direction $v$, the point $a_0$ and the index $j$ are specified by $a_0\in F\cap\ZZ^N$, $a_0-v\notin F$ and $a_j=a_0+jv$. This gives the asserted Presburger graph. A single string has degree $h$, and the empty fiber contributes no term.
\end{proof}

\subsection{Matching the prescribed degrees}

\begin{proof}[Proof of Theorem~\ref{thm:assignment}]
For $x=(\nu,\gamma)$ choose $d_0$ by Lemma~\ref{lem:matching}, prescribing the first degrees on the initial edges of Theorem~\ref{thm:segment}. These degrees are distinct on each edge. Set $J=C_0(K-1)+1$, with $C_0$ as in Proposition~\ref{prop:firststrings}. At each $x$ let
\[ A=\{b:h-c_\nu(b)<J\},\qquad B=\{b:h-d_0(x,b)<J\}, \]
where $b$ runs over the occurring strings of content $\gamma$. The first $K$ strings belong to $A$ whenever they exist. The two sets have equal cardinality, at most $J^{N-r}$. Indeed, by Proposition~\ref{prop:moment} the number of strings in $A$ is bounded by the number of monomials of content $\gamma$ and degree greater than $h-J$. Their exponents $n_\beta$ satisfy
\[ \sum_{\beta>0}(\operatorname{ht}(\beta)-1)n_\beta<J. \]
Each of the $N-r$ nonsimple roots has exponent less than $J$. The content determines all the remaining exponents.

Give every string in $A$ its first degree. Pair $B\setminus A$ with $A\setminus B$ in increasing lexicographic order and give each string in the first set its partner's old degree $d_0$. Leave all other degrees outside $A$ unchanged. The new degrees on $A$ have exactly the old distribution on $B$, and the transferred degrees are at most $h-J$. This gives \eqref{eq:agreement} since $J\ge K$. No string at which $d_0$ was already correct belongs to either difference. In particular the assignment still agrees with the first degrees on the initial edges. It is independent of $H$.

\subhead{Controlling the graph}
On $A$ the graph is the union, for $0\le j<J$, of the tests
\[ (\nu,b)\in\mathcal S_j\setminus\mathcal S_{j+1},\qquad \sum_{l:i_l=i}b_l=\gamma_i\ (1\le i\le r),\qquad d=h-j. \]
Proposition~\ref{prop:layers} supplies fixed forms with polynomially bounded constants. Omitting the last equality tests membership in $A$. On the fixed graph of $d_0$, membership in $B$ requires just one further inequality.

Apply Lemma~\ref{lem:smallfibers} to $(b,d_0(x,b))$ in each of the two differences, with fiber bound $J^{N-r}$ and with nonnegativity included in the tests. Refine the two partitions by intersection. On each part the $i$th entry of the first list supplies a string and the $i$th entry of the second supplies its new degree. Clearing fixed denominators gives linear tests for these pairs. The unchanged part requires the old graph, $b\notin A$ and $d\le h-J$. The resulting Boolean formula has polynomial length in $K$ and polynomially bounded constants. The lists of linear forms and moduli are independent of $K$.

\subhead{Counting mutations}
For the actual parameters the coordinates of $x,b,d$ and of the distinguished candidate $a$ are all at most $H$. Use $l=\lceil\log_2(H+2)\rceil$ digits, most significant first. For each of the $s$ fixed forms $L$ the value $u$ on a prefix changes to $2u+L(\xi)$ when we read a column $\xi$. Track the true residues separately modulo a fixed common modulus $Q$. Choose a fixed $M\ge1$ bounding $|L(\xi)|$ and take $T$ one greater than the maximum of $M$ and all absolute thresholds. We can truncate each value to $[-T,T]$, since a value reaching either extreme stays on that side. At most $[Q(2T+1)]^s$ states suffice to decide the entire Boolean formula at the end.

We need the larger range only for the last $l_0=\lceil\log_2 T\rceil$ digits. Until then truncate at $\pm(M+1)$ instead. Indeed, if $u\ge M+1$, after $p$ more digits the value is at least $M+2^p$, and the negative case is symmetric. With at least $l_0$ digits left the final comparisons are therefore determined for this form. At the change of bound replace each such extreme by $\pm T$ with the same sign, keeping all other values and all residues. If $l\le l_0$, use the larger bound throughout.

Use the transitions just constructed with the weights of Theorem~\ref{thm:graph}, reading the digit places in reverse order. We determine the accepting states by testing the Boolean formula during preparation. The orders of $x$ and $a$ come from \eqref{eq:min} and Proposition~\ref{prop:tel}. The deterministic transitions count each tuple once, and the alphabet has fixed size. The number of additions, including the digit selectors, is
\[ O\bigl(l+l_0[Q(2T+1)]^s\bigr). \]
Since $T$ is polynomially bounded in $K$, this proves the additive bound. All powers have bit length polynomial in $K$ and $l$, so Lemma~\ref{lem:size} gives the preparation bound.
\end{proof}

\section{A Kronecker realization of the first degrees}\label{sec:modules}

In Section~\ref{sec:rank} we intersected a filtration step with two consecutive members of the flag ordered by strings. Their images under powers of $E$ give a representation of the Kronecker quiver $x\rightrightarrows y$.

Let $0=W_0\subset W_1\subset\cdots\subset W_b=W$ be a complete flag in $W=V(\lambda)_\mu$. Write $c_j$ for the least $d$ such that $W_j\cap F_d$ contains a vector outside $W_{j-1}$. For a perfect basis ordered by increasing string, $c_j$ is the first degree of the $j$th string by Lemma~\ref{lem:strings}. Define
\[ X_j=\bigoplus_{k\ge0}E^k W_j,\qquad X_j^+=EX_j,\qquad K_j=(X_j\overset{E}{\underset{\pi}{\rightrightarrows}}X_j^+), \]
where $\pi:X_b\to X_b^+$ is projection along $W$. The sums are direct since $E$ raises the $\rho^\vee$-eigenvalue by one. Set $Q_j=K_j/K_{j-1}$.

For a representation $Q$ its \emph{module $F$-polynomial} is $F_Q(u,v)=\sum_{r,s}\chi(\operatorname{Gr}_{(r,s)}Q)u^rv^s$, where $\operatorname{Gr}_{(r,s)}Q$ is the variety of subrepresentations of dimension vector $(r,s)$ and $\chi$ is the Euler characteristic. In the \emph{principal grading} of \cite{FZ} for an exchange matrix $B$ in the column convention, the initial variables have degrees $e_i$ and the coefficients $Y_i$ have degrees $-B_{\bullet i}$. Write $g_y$ for the $y$-coordinate of a cluster variable's degree.

\begin{prop}\label{prop:krvar}
The dimension vector of $Q_j$ is $(c_j+1,c_j)$. Suppose a seed with principal coefficients satisfies $B_{xy}=-2$ and $B_{yx}=2$. Starting at $x$, mutate alternately at $x,y$ for $\dim(Q_j)_x$ steps. The last new variable $Z_j$ has principal polynomial $F_{Q_j}(Y_x,Y_y)$ and
\[ c_j=-g_y(Z_j)=\deg_v F_{Q_j}=-\ord_t\bigl(t F_{Q_j}(t^{-1},q)\bigr),\qquad \lc_t\bigl(t F_{Q_j}(t^{-1},q)\bigr)=q^{c_j}. \]
\end{prop}
\begin{proof}
The map $E^k$ identifies $W_j/(W_{j-1}+(W_j\cap F_{k-1}))$ with $E^kW_j/E^kW_{j-1}$. This is a line for $0\le k\le c_j$ and zero thereafter. Choose $w\in W_j\cap F_{c_j}$ outside $W_{j-1}$. The classes of $E^iw$ give bases $x_0,\ldots,x_c$ and $y_1,\ldots,y_c$ at the two vertices, with $c=c_j$. The arrows send $x_i$ to $y_{i+1}$ and $y_i$, respectively, with $y_0=y_{c+1}=0$. Denote this representation by $I_c$.

We compare the module and exchange recurrences to fix the signs (see also \cite{CZ}). For $c>0$ give each basis vector its index as degree. The degrees are distinct at each vertex and the arrows are homogeneous, so the Euler characteristics count coordinate subrepresentations by \cite[Theorem~1]{CI}. Let $\epsilon_i$ indicate whether $y_i$ is chosen and set $\epsilon_0=\epsilon_{c+1}=1$. We may choose $x_i$ exactly when $\epsilon_i\epsilon_{i+1}=1$. Summing over consecutive choices gives
\[ P_c:=F_{I_c}(u,v)=(0,1)\begin{pmatrix}1&v\\1&v(1+u)\end{pmatrix}^{c}\binom{1}{1+u}. \]
This also holds for $I_0$, the simple at $x$. Thus $P_0=1+u$ and $P_1=1+v(1+u)^2$. By Cayley--Hamilton, $P_{c-1}P_{c+1}-P_c^2$ equals $u$ at $c=1$ and is multiplied by the determinant $uv$ at each step.

With $(u,v)=(Y_x,Y_y)$ the first two mutations give $P_0,P_1$ and leave coefficient columns $-e_x,-e_y$. Before mutation $c+2$ for $c\ge1$ the column to be mutated has coefficient part $-ce_x-(c-1)e_y$ and entry two at the other vertex. Indeed mutation negates this coefficient column and adds twice its old value to the next one. The other mutable variables stay initial and specialize to one. This gives exactly $P_{c-1}P_{c+1}=P_c^2+u^cv^{c-1}$.

The first two $g_y$-coordinates are $0,-1$. The squared term in each later exchange carries no principal coefficient, so these coordinates form an arithmetic progression. Finally any subrepresentation containing the whole space at $x$ contains both arrow images and hence the whole space at $y$. The unique term of highest $u$-degree is therefore $u^{c+1}v^c$, giving the remaining identities.
\end{proof}

\section{Uniform formulas and sharp mutation bounds}\label{sec:examples}

Can one fixed positive expression in the flag coefficients and $t$ recover first degrees at every height? We answer this for $V(m\omega_1)$ in types $B,C,D$ and for $V(m\omega_1+m'\omega_{n-1})$ in type $A_{n-1}$. The order of first occurrences of the colors will determine whether parity enters the formula.

\subsection{Cartan products of the vector representation and its dual}\label{sec:vector}

Use the standard orthogonal coordinates $\varepsilon_j$ and simple roots $\alpha_j=\varepsilon_j-\varepsilon_{j+1}$ for $j<n$. The last simple root is $\varepsilon_n$ in $B_n$, $2\varepsilon_n$ in $C_n$ and $\varepsilon_{n-1}+\varepsilon_n$ in $D_n$. Assume $n\ge2$ in $B,C$ and $n\ge4$ in $D$. In the vector representation $V$ choose weight vectors $v_j,v_{\bar j}$ of weights $\varepsilon_j,-\varepsilon_j$. In $B_n$ write $x$ for a nonzero vector of weight zero. For $\mu=\sum_j\mu_j\varepsilon_j$, set $\mu_j^\pm=[\pm\mu_j]_+$ and
\[ L=\prod_j v_j^{\mu_j^+}v_{\bar j}^{\mu_j^-},\qquad d_L=\sum_j\big((j-1)\mu_j^++(d_V-j)\mu_j^-\big), \]
where $d_V=2n+1,2n,2n-1$ in types $B,C,D$, respectively. Products here and below are Cartan products.

In $\iw$ list the positions $t_1<\cdots<t_p$ where a color first occurs. In type $D$ count the two fork colors together, using whichever occurs first. Thus $p=n$ in $B,C$ and $p=n-1$ in $D$. In type $B$ define $\ell$ by $i_{t_\ell}=n$.

We describe fixed columns $b_k\in\NN^N$ for this word. Start with zeros before $t_k$, enter one at $t_k$ and complete the string by successive maximal raises along the remaining letters on the following vector, where $j=i_{t_k}$.
\[ \begin{array}{c|c|c|c|c}
 & j<n & j=n\ (B) & j=n\ (C) & j=n\ (D)\\ \hline
 \text{vector} & v_jv_{\overline{j+1}} & v_n & v_n^2 & v_{n-1}v_n
\end{array} \]
For instance, $b_\ell=\lead(x)$ in type $B$. For a given string $a$, solve
\[ a_{t_j}-\lead(L)_{t_j}=\sum_{k\le j}(b_k)_{t_j}z_k\qquad(1\le j\le p). \]
The coefficient matrix is unit lower triangular.

In type $A_{n-1}$ with $n\ge3$ choose the standard basis $x_i$ and its dual $y_i$ so that $e_jx_{j+1}=x_j$ and $e_jy_j=-y_{j+1}$. Lift the weight $\mu$ to the integer tuple
\[ (\mu_1,\ldots,\mu_n)=m\varepsilon_1-m'\varepsilon_n-\sum_i\gamma_i\alpha_i. \]
Here $p=n-1$, $L=\prod_i x_i^{\mu_i^+}y_i^{\mu_i^-}$ and $d_L=\sum_i((i-1)\mu_i^++(n-i)\mu_i^-)$. Use $x_jy_{j+1}$ in the rule for $b_k$ and the same triangular system for $z_k$.

\begin{theorem}\label{thm:vectors}
Let $\lambda=m\omega_1+m'\omega_{n-1}$ in type $A_{n-1}$ and $\lambda=m\omega_1$ in types $B_n,C_n,D_n$. For every reduced word for $w_0$ and every string $a$ of weight $\mu$ in $V(\lambda)$ the integers $z_k$ are nonnegative and $a=\lead(L)+\sum_k z_k b_k$. The first degree is
\[
 c_\lambda(a)=d_L+
 \begin{cases}
 \displaystyle\sum_{k=1}^{n-1}kz_k &(A_{n-1}),\\
 \displaystyle\sum_{k\ne\ell}2kz_k+\ell z_\ell+(n-\ell)(\gamma_n\bmod 2)&(B_n),\\
 \displaystyle\sum_{k=1}^n(2k-1)z_k &(C_n),\\
 \displaystyle\sum_{k=1}^{n-1}2kz_k &(D_n).
 \end{cases}
\]
One fixed positive expression on the original flag seed works at every height in types $A,C,D$, and in type $B$ exactly when $\ell=n$. In these cases each orthant in the chosen coordinates of $\mu$ admits a Laurent monomial in $Y^*$, and positive parts give a single expression across orthants. In the remaining cases the optimal mutation count on extensions through height $H$ is $\Theta(\log(H+2))$ for an ordinary coefficient or a quotient of compatible principal polynomials.
\end{theorem}

For the graded multiplicities in types $B,C,D$ at dominant weights with nonnegative orthogonal coordinates see Lecouvey \cite[Corollary~4.2.4]{LecBCD}. Theorem~\ref{thm:vectors} assigns the degrees to individual leading strings and records the dependence on the word.

\begin{proof}
We construct a basis of the weight space from zero-weight quadratics. Their leading strings will distinguish the basis vectors, and their highest coefficients under $\exp(zE)$ will show that no linear combination lowers the largest filtration degree of its summands.

\subhead{The two end nodes of type $A$}
The subalgebra generated by the standard module and its dual is $\CC[x_1,\ldots,x_n,y_1,\ldots,y_n]/(\sum_i x_i y_i)$. Indeed, the invariant relation vanishes in the Cartan product and products generate each bidegree by irreducibility. The dimension in bidegree $(m,m')$ is the dimension of the polynomial space of that bidegree minus the dimension in bidegree $(m-1,m'-1)$, with negative degrees giving zero. This is $\dim V(\lambda)$ by Weyl's formula \cite[\S28.1]{LieNotes}.

The weight space is $L$ times the homogeneous polynomials of degree $m-\sum_i\mu_i^+$ in the $x_i y_i$ modulo their sum. For $1\le k<n$ choose a polynomial $P_k$ with
\[ P_k(t+1)-P_k(t)=\prod_{a<k}(t-i_{t_a}),\qquad H_k=\sum_i P_k(i)x_i y_i. \]
The first differences form a triangular basis on $1,\ldots,n-1$ in order of first occurrence. Thus the $H_k$ form a basis of the diagonal span modulo the relation. Applying $e_j$ gives the first difference at $j$ times $x_jy_{j+1}$, killed by $e_j$. Hence $\lead(H_k)=b_k$.

Writing $\Delta P(i)=P(i+1)-P(i)$, we obtain $E^aH_k=\sum_{i=1}^{n-a}\Delta^a P_k(i)x_i y_{i+a}$ for $0\le a<n$. Thus $E^kH_k$ is a nonzero multiple of $\sum_{i=1}^{n-k}x_i y_{i+k}$ and $E^{k+1}H_k=0$. These last nonzero derivatives are algebraically independent, as seen by setting $x_1=1$, $x_i=0$ for $i>1$ and $y_1=0$. The basis vectors $L\prod_k H_k^{z_k}$ have distinct strings by triangularity. Their highest coefficients under $\exp(zE)$ are independent, since $L$ contributes the common factor $x_1^{\sum_i\mu_i^+}y_n^{\sum_i\mu_i^-}$ up to a nonzero scalar. Consequently their degrees $d_L+\sum_k kz_k$ are the first degrees of their strings.

\subhead{The weight spaces in types $B,C,D$}
The Cartan algebra $\bigoplus_{m\ge0}V(m\omega_1)$ is $\operatorname{Sym}V$ in type $C$ and $\operatorname{Sym}V/(Q)$ in types $B,D$, where $Q$ is the invariant quadratic. Indeed, $v_1^m$ generates the highest weight summand, and Weyl's dimension formula \cite[\S28.1]{LieNotes} gives the dimension of the symmetric power in $C$ and the difference of the dimensions in degrees $m$ and $m-2$ in $B,D$. These algebras are domains since $Q$ is nondegenerate of rank greater than two.

Every monomial of weight $\mu$ factors as $L$ times a zero-weight monomial. In type $C$ the zero-weight algebra is polynomial in the $v_jv_{\bar j}$. In $D$ the relation eliminates one of these products. In $B$ it expresses $x^2$ in terms of the products, so the zero-weight algebra is free with basis $1,x$ over their polynomial ring. Thus for any basis $H_1,\ldots,H_p$ of the zero-weight quadratics a basis of the required weight space is
\[ Lx^\epsilon\prod_k H_k^{u_k},\qquad u_k\in\NN,\qquad 2\sum_k u_k=m-\sum_j|\mu_j|-\epsilon. \]
In type $B$ choose $\epsilon\in\{0,1\}$ by parity. In the other types take $\epsilon=0$ and omit $x$.

\subhead{The principal chain}
The invariant form identifies $\operatorname{Sym}^2 V$ with the symplectic Lie algebra in type $C$ and with the self-adjoint endomorphisms in types $B,D$. In the orthogonal cases $Q$ corresponds to a scalar matrix. The action on endomorphisms is by commutators.

The simple arrows give a single Jordan chain for $E$ in $B,C$. In $D$ the two paths through weights $\pm\varepsilon_n$ meet again at $\varepsilon_{n-1}$. Indeed let $u=e_{n-1}v_{\overline{n-1}}$ and $v=e_nv_{\overline{n-1}}$. The fork operators commute, so $E(u-v)=0$ and $E(u+v)=2e_ne_{n-1}v_{\overline{n-1}}\ne0$. The vectors $u,v$ are isotropic with nonzero pairing. Thus $u+v$ continues the long chain and $u-v$ spans its orthogonal complement. In all three types normalize the long chain $w_1,\ldots,w_{d_V}$ by $Ew_{j+1}=w_j$. It follows that $v_j,v_{\bar j}$ have degrees $j-1,d_V-j$, including the two middle vectors in type $D$. Hence $L$ has degree $d_L$, and in $B$ the vector $x$ has degree $n$.

\subhead{Choosing the quadratics}
On the long chain a zero-weight quadratic has diagonal entries $h_j$. They satisfy $h_{d_V+1-j}=-h_j$ in $C$ and $h_{d_V+1-j}=h_j$ in $B,D$, where in the latter cases a common additive constant is immaterial. In $D$ the two middle weight vectors have equal diagonal entries by self-adjointness. Thus the killed line has the same entry as $w_n$. Commuting with the simple arrows shows that color $j$ kills the quadratic exactly when $h_{j+1}-h_j=0$ for $1\le j\le p$. Both fork colors use the difference at $n-1$.

Let $j_k=i_{t_k}$, replacing either fork color by $n-1$ in type $D$. Write $s_j=j-d_V/2$. Define $H_k$ by prescribing all its first differences,
\[ h_{j+1}-h_j=\prod_{a<k}(s_j^2-s_{j_a}^2)
 \begin{cases}1 &(C),\\ s_j &(B,D),\end{cases}
 \qquad 1\le j<d_V. \]
The reflection symmetry gives the required diagonal entries. The numbers $s_j^2$ are distinct for $1\le j\le p$, and $s_j$ never vanishes when $d_V$ is odd. Hence the first nonzero raise occurs at $t_k$, and the triangular array of differences shows that these quadratics form a basis.

On the $d$th superdiagonal of $(\operatorname{ad}E)^d H_k$ the entries are the $d$th forward differences of $h_j$. Thus the last nonzero commutator is a nonzero multiple of $E^{d_k}$, where $d_k=2k-1$ in $C$ and $d_k=2k$ in $B,D$. In $D$ both sides vanish on the killed line. Denote the quadratic corresponding to $E^{d_k}$ by $T_k$. The invariant form pairs chain indices summing to $d_V+1$. Hence each term of $T_k$ has index sum $d_V+1-d_k$, and the entry at $(1,1+d_k)$ gives a nonzero term in $w_1w_{d_V-d_k}$. Starting with $T_p$, a multiple of $w_1^2$, each successive quadratic in decreasing order of $k$ introduces a new variable $w_{d_V-d_k}$. This proves algebraic independence. It persists modulo $Q$, since no $T_k$ uses $w_{d_V}$ and $Q$ has positive degree in $w_{d_V}$.

The highest coefficients under $\exp(zE)$ of the basis vectors $Lx^\epsilon\prod_k H_k^{u_k}$ are therefore independent. Up to nonzero constants they are the monomials $\prod_k T_k^{u_k}$ multiplied by the same nonzero factor from $Lx^\epsilon$.

\subhead{Reading the strings}
At $t_k$ the first raise gives a multiple of the vector in the table, except at the short color in $B$. Except at that color twice the simple root is absent from the quadratic weights. At the short color the second commutator has entry $2(h_n-h_{n+1})\ne0$ at $(n,n+2)$. Both $H_\ell$ and $x^2$ are killed by all earlier colors and their maximal raises at $n$ are proportional to $v_n^2$. Thus $\lead(H_\ell)=2\lead(x)$ in $B$, while $\lead(H_k)=b_k$ in all other cases.

Since leading strings add, the basis vectors give $z_k=u_k$ except that $z_\ell=2u_\ell+\epsilon$ in $B$. By triangularity their strings are distinct. A vector with a prescribed leading string must contain the corresponding basis vector. Independence of the highest coefficients shows that its degree cannot be smaller. Adding the degrees gives the asserted formula in $C,D$. In $B$ we have $\epsilon\equiv m-\sum_j\mu_j=\gamma_n\pmod2$, and the short color contributes $2\ell u_\ell+n\epsilon=\ell z_\ell+(n-\ell)\epsilon$, as claimed.

\subhead{Dependence on the word}
Recover $\mu$ from $\lambda$ and $\gamma$, using the specified lift in type $A$. On a fixed orthant $\lead(L)$ and $d_L$ are integral linear in $\mu$. Except for parity, solving for $z_k$ and evaluating the degree use integral linear operations on the orders in Proposition~\ref{prop:tel}. Across orthants only positive parts are needed.

For $\ell<n$ in $B$ use the strings $m\lead(x)$ at weight zero. Their initial degrees form a ray by homogeneity of the inverse in Proposition~\ref{prop:sweep}. It is primitive since $\ord_t\Lambda_1=m$. At height $nm$ the first degree is
\[ \ell m+(n-\ell)(m\bmod2). \]
Proposition~\ref{prop:parity} below excludes a fixed positive expression and gives the logarithmic lower bound. For the upper bound apply Theorem~\ref{thm:graph} to the degree formula, using the capped highest weight $\min(m,\gamma_1)\omega_1$ and its corresponding weight by Lemma~\ref{lem:tests}. The occurrence and degree conditions are Presburger and all parameters are bounded by $H$.
\end{proof}

\subsection{Symplectic rows}\label{sec:symrow}

In type $C_n$ take $\lambda=m\omega_1$ and $\iw=(1,\ldots,n)^n$. Only $\mu$ and the first $n$ entries of $a$ are needed. In a weakly increasing row of length $m$ and weight $\mu$ on $1<\cdots<n<\bar n<\cdots<\bar1$, match as many pairs $i,\bar i$ as possible. If $r_i$ pairs are formed, the two letters occur $r_i+\mu_i^+$ and $r_i+\mu_i^-$ times. With $\mu_{n+1}^+=0$ we have
\[ a_i=\mu_{i+1}^++\sum_{j\le i}(r_j+\mu_j^-)\quad(1\le i\le n),\qquad c_\lambda(a)=d_L+\sum_i(2i-1)r_i. \]
Indeed, reading from the right at $i<n$, the $\overline{i+1}$'s cancel as many $i+1$'s as possible. The remaining $\mu_{i+1}^+$ letters $i+1$ and all current $\bar i$'s are raised. Color $n$ raises the remaining barred letters. This gives the first formula. In Theorem~\ref{thm:vectors} the first copy of $(1,\ldots,n)$ takes $H_j$ to a multiple of $v_jv_n$ by one raise at each color from $j$ through $n$. The factors of $L$ account for the unpaired letters. The triangular system therefore gives $z_i=r_i$, proving the second formula. At dominant weights this is the row statistic of \cite[Proposition~3.2.3]{Lec}, identified with symplectic charge in \cite[proof of Theorem~1.4]{DGT}. Our $i$ corresponds to $n+1-i$ there.

The sequence $W$ has length $n\binom n2$ for every $m$ since each color occurs $n$ times. For dominant $\mu$ one Laurent monomial suffices. Set $\Gamma_0=1$ and $M_i=\Gamma_{i-1}\Gamma_i^{-1-\ind_{\{i=n\}}}\prod_{j=i}^n\Lambda_j$. By \eqref{eq:S}--\eqref{eq:G} we have $\ord_t S_i=a_i$ and $\ord_t M_i=\mu_i$. Eliminating the $r_i$ by successive differences of $a_i-\mu_{i+1}^+$ gives
\[ c_\lambda(a)=(2n-1)a_n-2\sum_{i<n}a_i+\sum_{i=2}^n(i+1)\mu_i=\ord_t\left(\frac{S_n^{2n-1}}{\prod_{i<n}S_i^2}\prod_{i=2}^n M_i^{i+1}\right). \]

\subsection{A parity obstruction in type \texorpdfstring{$C_2$}{C2}}

For $C_2$ the preceding calculation uses two mutations for all $V(m\omega_1)$. We compare the two words on $V(m\omega_2)_0$. Here $A_{12}=-2$, $A_{21}=-1$ and $\omega_2=\alpha_1+\alpha_2$, so $\gamma=(m,m)$. For $1212$ and $0\le j\le\lfloor m/2\rfloor$ set
\begin{equation}\label{eq:ray}
 a(j)=(m-2j,m-j,2j,j),\qquad
 g(j)=(2j-m,0,m-2j,j,0,m-j).
\end{equation}

\begin{prop}\label{lem:C2}
For $1212$ the strings of $V(m\omega_2)_0$ are the $a(j)$ in \eqref{eq:ray}, with extended degrees $g(j)$ and first degrees $2\lceil m/2\rceil+2j$. For $2121$ the strings are $(j,m,m-j,0)$ with first degrees $2m-2j$, in the same range of $j$. In particular
\[ K_{\lambda,0}(q)=q^{2\lceil m/2\rceil}\sum_{j=0}^{\lfloor m/2\rfloor}q^{2j}. \]
\end{prop}
\begin{proof}
Under $C_2\simeq B_2$ the nodes interchange. To see the cancellation explicitly choose a basis $v_0,\ldots,v_4$ of $V(\omega_2)$ with weights $(0,1),(2,-1),(0,0),(-2,1),(0,-1)$ in fundamental coordinates and normalize the nonzero arrows by
\[ e_2v_1=v_0,\qquad e_1v_2=v_1,\qquad e_1v_3=v_2,\qquad e_2v_4=v_3. \]
The invariant relation $2v_0v_4-2v_1v_3+v_2^2=0$ leaves the zero-weight algebra $\CC[X,Y]$ with $X=v_2$ and $Y=v_0v_4$. Their filtration degrees are two and four. For $Z=X^2-6Y$ the terms of degrees four and three cancel, since $\exp(zE)X=X+zv_1+z^2v_0/2$ and
\[ \exp(zE)Y=v_0(v_4+zv_3+z^2v_2/2+z^3v_1/6+z^4v_0/24). \]
The coefficient of $z^2$ in $\exp(zE)Z$ is $v_1^2-2v_0v_2\ne0$.

For $1212$ the strings of $X,Y$ are $(1,1,0,0)$ and $(0,1,2,1)$, so $Z$ has the string of $X^2$. With $f=\lfloor m/2\rfloor$ the vectors $X^{m-2f}Z^{f-j}Y^j$ have distinct strings $a(j)$ and distinct degrees $2m-2f+2j$. They form a basis, so these are the first degrees. To check $g(j)$, write $d=m-2j\ge0$. Mutations $2,1$ give the row $(d,-d,d,j,0,m-j)$, which \eqref{eq:decode} sends to $(a(j),m\omega_2)$.

For $2121$ the strings of $X,Y$ are $(0,1,1,0)$ and $(1,2,1,0)$. Now $Z$ has the string of $Y$. The basis $X^{m-2j}Z^j$ gives the asserted strings and degrees. Thus the order of the single Laurent monomial $\Lambda_2^{2}S_1^{-2}$ suffices for this word.
\end{proof}

Return to $1212$. On the ray $j=0$ the initial degree is $g(0)=m(-1,0,1,0,0,1)$. We have
\[ a(0)=(m,m,0,0),\qquad c_{m\omega_2}(a(0))=m+(m\bmod 2). \]
Every positive expression in the flag coefficients alone has order in $m\ZZ$ on this ray. For odd $m\ge3$ the first degree is $m+1$. Thus the scale in Remark~\ref{rem:scale} is sometimes necessary.

Even if we allow powers of $t$ in the substitutions, the order of a single principal polynomial is the minimum of affine functions of $m$, hence concave. The first degrees at $m=1,2,3,4$ are $2,2,4,4$. Their successive differences $0,2,0$ are neither nonincreasing nor nondecreasing. No affine shift or change of sign can restore concavity. A quotient of principal polynomials can realize these degrees on every finite interval. We determine its cost next.

\subsection{Sharp mutation bounds on a ray}

Parity forces many changes of slope. Each mutation can at most double the number of intervals of linearity. Conversely, successive reflections halve the interval of possible values while preserving parity.

Let $u$ be a primitive integral degree vector and consider the ray $g=m u$. By primitivity there is a Laurent monomial $U$ in the flag coefficients with $\ord_t U=m$ on the ray. For an integer $M\ge1$ we require one formula to work at every integer $0\le m\le M$. We allow arbitrary skew-symmetrizable extensions and Laurent monomial substitutions in $Y,t$, fixed for the whole interval.

\begin{prop}\label{prop:parity}
Let $a,b>0$ be rational numbers such that $c=a+b$ and $d=2b$ are integers. Set
\[ f(m)=am+b(m\bmod 2)=cm-d\lfloor m/2\rfloor . \]
An ordinary coefficient of order $f(m)$ requires at least $\lceil\log_2 M\rceil$ mutations. For a quotient of principal polynomials of two compatible cluster monomials, with no additional monomial factor, at least $\lceil\log_2(M+1)\rceil$ mutations are necessary. For two compatible cluster variables, $\lceil\log_2 M\rceil+1$ mutations suffice.
\end{prop}
\begin{proof}
For the lower bounds, replace $m$ by a real variable $x\in[0,M]$ in the initial orders. Each mutation in \eqref{eq:y} or in the principal pattern compares two orders that are affine on each interval of the current subdivision. It can split each interval into at most two. After $s$ mutations all orders are affine on a common subdivision into at most $2^s$ intervals.

Let $F(x)$ be the order computed by the formula. At consecutive integers the values of $F(x)-ax-b/2$ alternate between $-b/2$ and $b/2$. By continuity there is a zero in every open unit interval. No affine piece contains two of these zeros, since an integer between them has nonzero value. Thus $2^s\ge M$. The same argument rules out any fixed positive expression valid for all $m$, since each addition can at most double the number of intervals.

\subhead{The extra interval for principal polynomials}
Suppose that a quotient of principal polynomials attains $2^s=M$. Each mutation must then split every preceding interval into two nonempty intervals. By sign coherence of the principal columns \cite[Corollary~5.5]{GHKK}, one exchange monomial contains no principal coefficients. Initially all principal polynomials have order zero. At each mutation choose the open subinterval where the monomial without principal coefficients has smaller order. Since its order is zero, all principal polynomials still have order zero on this subinterval.

On the closure of the last such subinterval we have $F=0$, since the quotient has no additional monomial factor. Hence $F(x)-ax-b/2<0$ throughout this piece. This leaves fewer than $M$ pieces for the required zeros, a contradiction. Thus $2^s\ge M+1$.

\subhead{Reflections by compatible mutations}
For the upper bound we successively reflect an integer in $[0,2^s]$ into $[0,2^{s-1}]$, then into $[0,2^{s-2}]$, and so on down to $[0,1]$. For instance, with $s=3$ the integer $5$ becomes $3$, then $1$, then $1$. Each reflection about an integer preserves parity, so the final value is the parity of the starting integer.

To realize the reflections, choose $\epsilon\in\{0,1\}$ and $s\ge0$ with $M+\epsilon\le2^s$. The shift will allow us to treat both floors and ceilings. Starting with $F_0=G_0=1$, define
\begin{equation}\label{eq:fold}
 F_j=F_{j-1}^2+(t^{2^{s-j}-\epsilon}U^{-1})^dG_{j-1}^2,\qquad
 G_j=G_{j-1}F_{j-1}\qquad(1\le j\le s).
\end{equation}
For $j\ge2$ we have $G_{j-1}=\prod_{i=1}^{j-2}F_i$. Thus the two terms defining $F_j$ use disjoint sets of earlier variables. By Lemma~\ref{lem:column} each $F_j$ takes one mutation at a new vertex, and all the resulting variables belong to one cluster.

Set $w_j=\ord_t(F_j/G_j)$, $x=m+\epsilon$ and $p_j=x+2w_j/d$. Then $p_0=x$ and
\[
\begin{aligned}
 w_j&=\min\{w_{j-1},\,d(2^{s-j}-x)-w_{j-1}\},\\
 p_j&=\min\{p_{j-1},\,2^{s-j+1}-p_{j-1}\}.
\end{aligned}
\]
The second line is precisely the reflection at $2^{s-j}$ on the upper half of $[0,2^{s-j+1}]$. Thus $p_s=x\bmod2$, giving $w_s=-d\lfloor x/2\rfloor$.

Take $\epsilon=0$ and $s=\lceil\log_2 M\rceil$. One further mutation gives $Q=1+U^{-c}G_s$. All $w_j$ are nonpositive, so $G_j=G_{j-1}F_{j-1}$ gives $\ord_t G_s\le0$ by induction. Consequently $F_s/Q$ has order $cm+w_s=f(m)$. When $s=0$ we use an unmutated variable for $F_0$.
\end{proof}

\begin{theorem}\label{thm:sharp}
For the strings $(m,m,0,0)$ in type $C_2$ with word $1212$, $0\le m\le M$ and $M\ge1$, the minimum number of mutations realizing the first degree by a quotient of principal polynomials of compatible cluster monomials, without an extra monomial factor, is $\lceil\log_2(M+1)\rceil$.
\end{theorem}
\begin{proof}
Proposition~\ref{prop:parity} with $a=b=1$ gives the lower bound. Since $\ord_t Y_3=m$ on this ray, take $U=Y_3$, $\epsilon=1$ and $s=\lceil\log_2(M+1)\rceil$ in \eqref{eq:fold}. The quotient $G_s/F_s$ has order $2\lfloor(m+1)/2\rfloor=2\lceil m/2\rceil$, as required.
\end{proof}

For two compatible cluster variables, $\lceil\log_2 M\rceil+1$ mutations suffice even for all the strings in \eqref{eq:ray}. Indeed, take $U=Y_3Y_4^2$, $\epsilon=0$ and $s=\lceil\log_2 M\rceil$ in \eqref{eq:fold}. Since $U,Y_4$ have orders $m,j$, one last mutation gives $Q=1+(UY_4)^{-2}G_s$ with $\ord_t(F_s/Q)=2\lceil m/2\rceil+2j$. This bound is sharp when $M$ is a power of two by restriction to $j=0$.

\appendix

\section{Constructing the matrices and bounding their size}\label{sec:extensionproofs}

\subsection{The exchange matrix}

We verify the reconstruction in Section~\ref{sec:triangular}. The two relevant times for the entry $(i,j)$ with $i<j$ are just before mutation $i$, when it is $T_{ij}$, and just before mutation $j$, when it must equal the prescribed $v_{ij}$.

\begin{proof}[Proof of Proposition~\ref{prop:initial}]
For scalars write $\delta(a,b)=[a]_+[b]_+-[-a]_+[-b]_+$. For $i<j$, expanding the product gives $M_{ij}=T_{ij}-\sum_{k<i}\delta(-T_{ki},T_{kj})$.
Immediately before mutation $i$ the entry in position $(i,j)$ is therefore $T_{ij}$. Indeed, by induction on $i$, each earlier mutation $k$ adds exactly the corresponding summand. Mutation at $i$ negates this entry. Immediately before mutation $j$ the same entry is
\[ -T_{ij}+\sum_{i<k<j}\delta(v_{ik},T_{kj})=v_{ij}. \]
Here we used induction on the later index $j$ and then the defining relation for $T$.

Let $e_j$ be the $j$th coordinate column and $c_j$ column $j$ of the lower half of the extended matrix just before mutation $j$. Starting with the identity, matrix mutation gives $c_j=e_j+\sum_{i<j}[T_{ij}]_+c_i$.
Indeed each earlier pivot column is nonnegative by induction. Thus $y^{c_j}=L_j$ by the formula for $y_j$. The unmutated top variables are one, so the exchange relation gives the prescribed $F_j$.
\end{proof}

\begin{proof}[Proof of Lemma~\ref{lem:size}]
Products, quotients and coordinate minima increase the maximum bit length of a formal exponent by at most one. A power adds at most the bit length of its exponent. Thus all prescribed entries, including their opposites under the fixed symmetrizer, are bounded in absolute value by an integer $B\ge2$ of polynomial bit length.

Number the auxiliary vertices in order of use. In each column of Proposition~\ref{prop:initial}, backward induction gives $|T_{ij}|\le B(1+B)^{j-i-1}$ for $i<j$. This bounds the auxiliary submatrix just after the fixed word. If the prescribed entry at an original vertex $i$ before mutation $j$ is $a_{ij}$, its value just after the fixed word is $a_{ij}-\sum_{k<j}\delta(a_{ik},T_{kj})$. This too has polynomial bit length, including for columns left unmutated. Undoing the fixed word preserves the bound.

During the forward calculation each auxiliary mutation adds to a top entry at most a product of two entries from its pivot row and column, already bounded above. Bottom entries grow by at most a factor of one plus the largest absolute top entry at each step. The successive substitutions in Lemma~\ref{lem:column} form linear combinations of earlier exponent vectors with these bottom entries as coefficients. Each step therefore adds only polynomially many bits. All matrices and the number of steps have polynomial size.
\end{proof}

\subsection{The coefficient matrices and their sizes}\label{sec:rowbounds}

In Section~\ref{sec:rows} we used rational matrices whose entries depend only on the root system, the word and the height bound. We verify the polynomial preparation bound at fixed type.

The substitutions are fixed polynomials over $\QQ$, computable by multiplication in the unipotent group, or by the finite Baker--Campbell--Hausdorff formula. A substituted monomial is a product of at most $H$ fixed polynomials in a fixed number of variables. The degree is $O(H)$. Choose an integer $D$ clearing the denominators in each fixed polynomial and a bound $C\ge D$ for the sum of its absolute coefficients after clearing. Multiplication by $D^H$ gives integral coefficients of absolute value at most $C^H$, hence of bit length $O(H+1)$. The same estimates hold for intermediate products. There are polynomially many contents, rows and columns.

The ranks in Lemma~\ref{lem:greedy} can therefore be computed in polynomial bit complexity. Indeed, after clearing denominators, the determinant of an $s$ by $s$ submatrix is bounded in absolute value by $s!C^{Hs}$. Rational elimination uses ratios of such minors. The number of tests is polynomial by the list bound in that lemma.

\subhead{Omitting comparisons in Theorem~\ref{thm:grecord}}

In each color order the $D_{ik}$ rows by decreasing $k$ and discard a row whenever it is in the span of earlier rows of that color. Likewise discard each $C$ row in the span of earlier $C$ rows. These operations preserve the span at every cut, since any discarded row that is active is already in the span of active rows. Assign the decreasing weights after these deletions. If $\dim\mathcal P_\eta=s$, at most $(r+1)s$ constraint rows remain. The surviving $C$ rows are exactly the pivot positions of the whole polynomial space in the word coordinates. We can find them without listing all candidates. Start with $W=\mathcal P_\eta$, realized by setting $\lambda_i=\eta_i$ in Lemma~\ref{lem:tests}. At each letter $i$ continue along the branches
\[ W_k=e_i^k(W\cap\ker e_i^{k+1})\qquad(k\ge0,\ W_k\ne0). \]
The dimensions of the $W_k$ sum to $\dim W$ by rank and nullity. By the argument at the end of Section~\ref{sec:moment}, the sequences of branch indices are precisely the leading exponents.

In $Q_{\eta,\sigma}(z,q,U)/Q_{\eta,\sigma}(1)$ one can first cancel $\prod_\rho A_{\rho,\sigma}^{p'(m+1)}$. Only selected rows then contribute comparison factors, with negative exponents.

\section*{Declaration of generative AI and AI-assisted technologies}
The authors used ChatGPT 6.0 pro and ChatGPT 6.2 Astra to explore proof arguments and revise the exposition.
The authors take full responsibility for the mathematical content.

\bibliographystyle{amsplain}

\begin{thebibliography}{GHKK18\quad}
\setlength{\baselineskip}{10.4pt}
\bibitem[BKK21]{BKK} P.~Baumann, J.~Kamnitzer, and A.~Knutson, \href{https://doi.org/10.4310/ACTA.2021.v227.n1.a1}{\emph{The Mirkovi\'c--Vilonen basis and Duistermaat--Heckman measures}}, Acta Math. \textbf{227} (2021), 1--101.

\bibitem[BZ97]{BZchart} A.~Berenstein and A.~Zelevinsky, \href{https://ems.press/journals/cmh/articles/187}{\emph{Total positivity in Schubert varieties}}, Comment. Math. Helv. \textbf{72} (1997), 128--166.

\bibitem[BZ01]{BZ} A.~Berenstein and A.~Zelevinsky, \href{https://arxiv.org/abs/math/9912012}{\emph{Tensor product multiplicities, canonical bases and totally positive varieties}}, Invent. Math. \textbf{143} (2001), 77--128.

\bibitem[Bri10]{Brion} M.~Brion, \href{https://doi.org/10.5802/ccirm.1}{\emph{Introduction to actions of algebraic groups}}, Les cours du C.I.R.M. \textbf{1} (2010), no.~1, 1--22.

\bibitem[Bry89]{Br} R.-K.~Brylinski, \href{https://www.jstor.org/stable/1990941}{\emph{Limits of weight spaces, Lusztig's $q$-analogs, and fiberings of adjoint orbits}}, J. Amer. Math. Soc. \textbf{2} (1989), 517--533.

\bibitem[CZ06]{CZ} P.~Caldero and A.~Zelevinsky, \href{https://arxiv.org/abs/math/0604054v4}{\emph{Laurent expansions in cluster algebras via quiver representations}}, Mosc. Math. J. \textbf{6} (2006), 411--429.

\bibitem[CI11]{CI} G.~Cerulli Irelli, \href{https://doi.org/10.1007/s10801-010-0244-6}{\emph{Quiver Grassmannians associated with string modules}}, J. Algebraic Combin. \textbf{33} (2011), 259--276. Numbering as in \href{https://arxiv.org/abs/0910.2592v2}{arXiv:0910.2592v2}.

\bibitem[CH18]{CH} R.~Cluckers and I.~Halupczok, \href{https://doi.org/10.1112/tlm3.12011}{\emph{Definable sets up to definable bijections in Presburger groups}}, Trans. Lond. Math. Soc. \textbf{5} (2018), 47--70.

\bibitem[CLO15]{CLO} D.~A.~Cox, J.~Little, and D.~O'Shea, \href{https://doi.org/10.1007/978-3-319-16721-3}{\emph{Ideals, Varieties, and Algorithms: An Introduction to Computational Algebraic Geometry and Commutative Algebra}}, 4th ed., Undergraduate Texts in Mathematics, Springer, Cham, 2015.

\bibitem[DGT20]{DGT} M.~Do\l\k{e}ga, T.~Gerber, and J.~Torres, \href{https://doi.org/10.1016/j.jalgebra.2020.05.030}{\emph{A positive combinatorial formula for symplectic Kostka--Foulkes polynomials I: Rows}}, J. Algebra \textbf{560} (2020), 1253--1296. Numbering as in \href{https://arxiv.org/abs/1911.06732}{arXiv:1911.06732}.
\bibitem[Dub90]{Dube} T.~W.~Dub\'e, \href{https://doi.org/10.1137/0219053}{\emph{The structure of polynomial ideals and Gr\"obner bases}}, SIAM J. Comput. \textbf{19} (1990), 750--773.
\bibitem[Edm71]{Edmonds} J.~Edmonds, \href{https://doi.org/10.1007/BF01584082}{\emph{Matroids and the greedy algorithm}}, Math. Programming \textbf{1} (1971), 127--136.

\bibitem[Eti20]{LieNotes} P.~Etingof, \href{https://math.mit.edu/~etingof/lnlg.pdf}{\emph{Lie Groups and Lie Algebras, I}}, MIT 18.745 lecture notes, 2020.

\bibitem[Fei26a]{Sch} J.~Fei, \href{https://hexagonmath.org/2611.00668v2}{\emph{Schubert Cox Rings and Root Operators}}, Hexagon 2611.00668v2 (2026).

\bibitem[Fei26b]{FeiTheta} J.~Fei, \href{https://hexagonmath.org/2611.00790v4}{\emph{Crystal Structures on Theta Bases}}, Hexagon 2611.00790v4 (2026).

\bibitem[Fei26c]{CT} J.~Fei, \href{https://hexagonmath.org/2612.01224v5}{\emph{Cluster Realization of Tensor Products of Crystals}}, Hexagon 2612.01224v5 (2026).

\bibitem[FZ07]{FZ} S.~Fomin and A.~Zelevinsky, \href{https://arxiv.org/abs/math/0602259}{\emph{Cluster algebras IV: Coefficients}}, Compos. Math. \textbf{143} (2007), 112--164.

\bibitem[FO25]{FO} N.~Fujita and H.~Oya, \href{https://arxiv.org/abs/2002.09912v3}{\emph{Newton--Okounkov polytopes of Schubert varieties arising from cluster structures}}, Trans. Amer. Math. Soc. Ser. B \textbf{12} (2025), 910--973.

\bibitem[GR15]{GR} V.~Ginzburg and S.~Riche, \href{https://arxiv.org/abs/1306.6754v2}{\emph{Differential operators on $G/U$ and the affine Grassmannian}}, J. Inst. Math. Jussieu \textbf{14} (2015), 493--575. Numbering as in arXiv:1306.6754v2.

\bibitem[GHKK18]{GHKK} M.~Gross, P.~Hacking, S.~Keel, and M.~Kontsevich, \href{https://arxiv.org/abs/1411.1394}{\emph{Canonical bases for cluster algebras}}, J. Amer. Math. Soc. \textbf{31} (2018), 497--608.

\bibitem[JLZ00]{JLZ} A.~Joseph, G.~Letzter, and S.~Zelikson, \href{https://doi.org/10.1090/S0894-0347-00-00347-7}{\emph{On the Brylinski--Kostant filtration}}, J. Amer. Math. Soc. \textbf{13} (2000), 945--970.

\bibitem[Kav15]{Kaveh} K.~Kaveh, \href{https://arxiv.org/abs/1101.1687}{\emph{Crystal bases and Newton--Okounkov bodies}}, Duke Math. J. \textbf{164} (2015), 2461--2506.

\bibitem[Lec05]{Lec} C.~Lecouvey, \href{https://doi.org/10.1007/s10801-005-6909-x}{\emph{Kostka--Foulkes polynomials cyclage graphs and charge statistic for the root system $C_n$}}, J. Algebraic Combin. \textbf{21} (2005), 203--240.
\bibitem[Lec06]{LecBCD} C.~Lecouvey, \href{https://doi.org/10.1016/j.ejc.2005.01.006}{\emph{Combinatorics of crystal graphs and Kostka--Foulkes polynomials for the root systems $B_n,C_n$ and $D_n$}}, European J. Combin. \textbf{27} (2006), 526--557. Numbering as in \href{https://arxiv.org/abs/math/0406574}{arXiv:math/0406574}.
\bibitem[Lit98]{Lit} P.~Littelmann, \href{https://doi.org/10.1007/BF01236431}{\emph{Cones, crystals, and patterns}}, Transform. Groups \textbf{3} (1998), 145--179.

\bibitem[Lus83]{Lus} G.~Lusztig, \href{https://numdam.org/item/AST_1983__101-102__208_0/}{\emph{Singularities, character formulas, and a $q$-analog of weight multiplicities}}, in \emph{Analyse et topologie sur les espaces singuliers (II--III)}, Ast\'erisque \textbf{101--102} (1983), 208--229.

\bibitem[Mal19]{Mal} A.~Maletzky, \href{https://doi.org/10.1007/978-3-030-23250-4_11}{\emph{Formalization of Dub\'e's degree bounds for Gr\"obner bases in Isabelle/HOL}}, in \emph{Intelligent Computer Mathematics}, Lecture Notes in Comput. Sci. \textbf{11617} (2019), 155--170.

\bibitem[WB95]{WB} P.~Wolper and B.~Boigelot, \href{https://orbi.uliege.be/handle/2268/74877}{\emph{An automata-theoretic approach to Presburger arithmetic constraints}}, Lecture Notes in Comput. Sci. \textbf{983} (1995), 21--32.
\end{thebibliography}

\end{document}